\documentclass[11pt]{article}
\usepackage[T1]{fontenc}
\usepackage{lmodern}
\usepackage{amsmath,amssymb,amsthm}
\usepackage[a4paper,textwidth=155mm,textheight=232mm,centering,headheight=14pt]{geometry}
\usepackage{tikz,adjustbox,booktabs,placeins}
\usepackage[numbers,sort]{natbib}

\usepackage[hidelinks]{hyperref}
\usetikzlibrary{arrows.meta,positioning,calc}
\definecolor{plaincolor}{RGB}{35,95,175}
\definecolor{tagcolor}{RGB}{196,85,20}
\definecolor{peripheralcolor}{RGB}{15,125,112}
\tikzset{boundary/.style={draw=black!65,line width=.8pt},plainarc/.style={draw=plaincolor,line width=1.1pt},tagarc/.style={draw=tagcolor,line width=1.1pt},peripheralarc/.style={draw=peripheralcolor,line width=1.05pt},qvertex/.style={circle,draw=black!40,fill=white,inner sep=3pt},quiver/.style={-{Latex[length=2mm]},line width=.8pt},facevertex/.style={fill=white,inner sep=3pt},relationedge/.style={line width=.8pt,draw=black!60}}

\newcommand{\puncturedfive}{%
 \coordinate (p) at (0,0);
 \foreach \i in {0,...,4}{\coordinate (v\i) at ({90+72*\i}:\rad);}
 \draw[boundary] (v0)--(v1)--(v2)--(v3)--(v4)--cycle;
 \foreach \i in {0,...,4}{\fill (v\i) circle (1.25pt);
  \node at ({90+72*\i}:{\rad+0.20}) {\scriptsize$\i$};}
 \fill (p) circle (1.6pt);
}
\newcommand{\tagmark}[1]{\node[inner sep=0pt,text=tagcolor] at (#1) {\scriptsize$\times$};}
\newcommand{\arcplot}[3]{%
 \draw[#3] plot[domain=0:#1,samples=121,variable=\t]
 ({\rad*cos(36)/cos(72*\t-36-72*floor(\t))*(1-#2*sin(180*\t/#1))*cos(90+72*\t)},
  {\rad*cos(36)/cos(72*\t-36-72*floor(\t))*(1-#2*sin(180*\t/#1))*sin(90+72*\t)});
}

\hypersetup{pdftitle={Chiral differential operators and global vertex algebras on acyclic cluster varieties},
  pdfauthor={Xiaomin Tang and Yu Zhang}}
\theoremstyle{plain}
\newtheorem{theorem}{Theorem}[section]
\newtheorem{lemma}[theorem]{Lemma}
\newtheorem{corollary}[theorem]{Corollary}

\theoremstyle{plain}
\numberwithin{equation}{section}
\newcommand{\C}{\mathbb C}
\newcommand{\dl}{\mathrm d\log}
\newcommand{\tr}{\operatorname{tr}}
\newcommand{\np}[1]{\mathopen{:}#1\mathclose{:}}
\newcommand{\CS}{\operatorname{CS}_3}
\newtheorem{proposition}[theorem]{Proposition}
\newcommand{\A}{\mathcal A}
\newcommand{\U}{\mathcal U}
\newcommand{\Spec}{\operatorname{Spec}}
\allowdisplaybreaks[1]
\newcommand{\paperdoi}[1]{\href{https://doi.org/#1}{\nolinkurl{doi:#1}}}
\title{\vspace{-\baselineskip}Chiral differential operators and global vertex algebras\\on acyclic cluster varieties}
\author{Xiaomin Tang\thanks{Corresponding author.}\qquad Yu Zhang\\[.6ex]
  \small School of Mathematics and Statistics, Heilongjiang University\\
  \small Harbin 150080, P.~R. China\\
  \small \href{mailto:tangxm@hlju.edu.cn}{\nolinkurl{tangxm@hlju.edu.cn}}
  \qquad \href{mailto:zhanyu@hlju.edu.cn}{\nolinkurl{zhanyu@hlju.edu.cn}}}
\date{}
\begin{document}
\maketitle
\begin{abstract}
For every $n\ge4$ we glue the same logarithmic free fields on the seed tori of type $D_n$ in two ways and prove that the resulting global sections are nonisomorphic as abstract complex vertex algebras. Both have central charge $2n$ and the same coefficient-free cluster algebra in weight zero. One gluing uses tagged flips of a punctured polygon, the other the Jacobian of the exchange equations for an arbitrary acyclic seed. From a hypothetical isomorphism we recover an isomorphism of function rings by projection. The weight-one pairing then forces a sum of two residues to vanish, whereas the two fork mutations give the value $2$. The Jacobian construction yields a conformal sheaf of chiral differential operators for every coefficient-free complex cluster algebra admitting an acyclic seed. A finite intersection computes its global sections in every weight. In type $A_n$ the polygon and fan matrix lifts are gauge equivalent. In types $B_2=C_2$ and $G_2$ the lifts extend across the deep point.
\end{abstract}

\noindent\textit{2020 Mathematics Subject Classification.}
17B69 (primary), 13F60 and 14F10 (secondary).

\smallskip
\noindent\textit{Keywords.} Cluster algebra, vertex algebra, chiral differential
operator, seed torus, mutation.

\section{Introduction}
Can the abstract vertex algebra of global sections distinguish two ways of gluing the same local free fields? Our main result, Theorem~\ref{thm:abstract}, gives an affirmative answer in type $D_n$ for every $n\ge4$. The gluing by tagged flips and the gluing by exchange Jacobians give nonisomorphic vertex algebras, even after forgetting the conformal vector, the grading and the distinguished copy of the cluster algebra.

To see why the gluing requires a correction, consider the pentagon of type $A_2$. Its cluster variables satisfy
\[
 z_0=x,\quad z_1=y,\qquad z_{j-1}z_{j+1}=1+z_j,
 \qquad (z_5,z_6)=(x,y).
\]
Write $q_x=\dl x$, $q_y=\dl y$. The momenta $p_x,p_y$ act on functions by $x\partial_x,y\partial_y$. For the elementary lift of each exchange, the composite on momenta is
\begin{equation}\label{eq:introdefect}
 \binom{p_x}{p_y}\longmapsto
 \binom{p_x}{p_y}+
 \frac{xy}{(1+x)(1+y)(1+x+y)}
 \binom{y^{-1}Ty}{-x^{-1}Tx},
\end{equation}
where $T$ is translation (Lemma~\ref{lem:rawpent}). This shift is contraction with a multiple of $q_x\wedge q_y$. It is invisible on functions and on the vector-field symbols of the momenta.

In higher rank we must cancel every loop defect, including its components along fixed coordinates. Transitions must also be regular wherever both endpoint clusters are invertible, even if an intermediate cluster variable vanishes.

Let $\A$ be a coefficient-free complex cluster algebra of rank $n$ with an acyclic seed. For a seed $\tau$ with coordinates $z_{\tau,i}$ put
\[
 X=\Spec\A,\qquad T_\tau=D\Big(\prod_i z_{\tau,i}\Big)\subset X,
 \qquad U=\bigcup_\tau T_\tau .
\]
The union $U$ is smooth, and $X\setminus U$ is the \emph{deep locus}. We glue the logarithmic free fields on the tori to a sheaf of chiral differential operators (CDOs) on $U$.

Malikov, Schechtman and Vaintrob constructed the chiral de Rham complex \cite{MSV}. Gorbounov, Malikov and Schechtman identified a characteristic class obstructing the descent of CDOs \cite{GMSI,GMS}. Here the acyclic presentation of Berenstein, Fomin and Zelevinsky \cite[Corollary~1.21]{BFZ} gives $[T_U]=[\mathcal O_U^{2n}]-[\mathcal O_U^n]$ in $K_0(U)$, so the class vanishes. The pentagon above shows why the prescribed lifts still require correction. Related constructions include the derived chiral de Rham complex of a local complete intersection \cite{MS}, CDOs in affine vertex algebra extensions \cite{Moriwaki} and mutations of free-field realizations of deformed $W$-currents \cite{BBF}.

For an acyclic seed $s$, a splitting of the exchange Jacobian completes each logarithmic tangent frame. The resulting transitions define a conformal sheaf $\mathcal D_s$ on $U$ (Theorem~\ref{thm:correction}). This applies to all finite Dynkin types
\[
 A_n,\ B_n,\ C_n,\ D_n,\ E_6,\ E_7,\ E_8,\ F_4,\ G_2
\]
by \cite[Theorem~1.4]{FZII}, and to infinite types admitting an acyclic seed.

The global sections recover $\A$ in weight zero \cite{Muller}. Using divisors \cite{GELS,PompiliSmertnig} and strata \cite{MullerLocal,LamSpeyerII}, Theorem~\ref{thm:global} reduces regularity in every weight to a fixed finite set of tori selected by a rank-one condition on exchange columns. On smooth affine bases the symbols give the arc algebra of the cotangent bundle and imply strong generation in weights zero and one (Theorem~\ref{thm:symbols}).

In types $A$ and $D$ we also lift flips of polygons and punctured polygons, building on the first author's earlier calculations. A \emph{seed gauge} fixes functions and shifts the momenta by a closed two-form regular on the entire seed torus. Write $\simeq_g$ for equivalence by a family of such gauges. Theorem~\ref{thm:surface} identifies the polygon and matrix lifts up to gauge for the type-$A$ fan. In type $D$ the tag correction cancels the defect on each punctured digon, yet no seed gauges identify the tagged lifts with the matrix lifts of the fan.

Gauge inequivalence alone leaves open the possibility of an abstract isomorphism $F$ of global sections. Even if $F$ mixes weights, its projection to weight zero induces a ring isomorphism on functions. Over its graph, Lemma~\ref{lem:jointframes} compares weight-one fields for arbitrary acyclic presentations. The double-pole pairing forces the discrepancy between the tagged and fan matrix lifts to have the form $b_j-b_i$ for regular two-forms $b_i$ on the seed tori. At the fork $aa'=bb'=1+w$, the sum of two residues at $w=-1$ vanishes on every such difference, even without closedness. For the actual discrepancy both residues equal $1$. This excludes $F$ for every cut parameter and every acyclic seed.

Section~\ref{sec:weighted} treats the exceptional trees, the double edges of $B_n,C_n,F_4$ and extension across the deep point in $B_2=C_2$ and $G_2$.

\section{Mutation and conformal descent}\label{sec:descent}
\subsection{Local fields and changes of frame}\label{sec:uniformdescent}
We use coefficient-free seeds $(\mathbf z,B)$ in $\mathcal F=\C(z_1,\ldots,z_n)$, with $B$ skew-symmetrizable \cite{FZI,FZII}. Put $[a]_+=\max(a,0)$. In direction $k$,
\begin{equation}\label{eq:matrixmutation}
\begin{aligned}
 z'_k&=F_k/z_k,\qquad F_k=\prod_i z_i^{[B_{ik}]_+}+\prod_i z_i^{[-B_{ik}]_+},\qquad z'_j=z_j\ (j\ne k),\\
 B'_{ij}&=\begin{cases}
 -B_{ij},&k\in\{i,j\},\\
 B_{ij}+[B_{ik}]_+[B_{kj}]_+-[-B_{ik}]_+[-B_{kj}]_+,& k\notin\{i,j\}.
 \end{cases}
\end{aligned}
\end{equation}
We use the notation $b_{ij}=B_{ij}$ for individual entries. The cluster variables are the entries of all clusters obtained by mutation, including the initial one. They generate $\A$ over $\C$. The seed is acyclic if the arrows $i\to j$ for $B_{ij}>0$ have no directed cycle. By the Laurent phenomenon \cite{FZI,FZLP},
\[
 R_\tau=\C[z_{\tau,i}^{\pm1}:1\le i\le n]=\A[z_{\tau,i}^{-1}:1\le i\le n],
 \qquad S_{\tau\sigma}=\mathcal O(T_\tau\cap T_\sigma)=R_\tau[z_{\sigma,i}^{-1}:1\le i\le n].
\]

Put $\U=\bigcap_\tau R_\tau$. Use $[a_\lambda b]=\sum_{m\ge0}\lambda^m a_{(m)}b/m!$ and $\np{ab}=a_{(-1)}b$ \cite{Kac,FBZ}. On a localization $R$ of $R_\tau$ the logarithmic free fields satisfy \cite{GMSI,GMS}
\begin{align*}
 D_i&=z_i\partial_{z_i},&\eta_i&=z_i^{-1}Tz_i,&Tf&=\sum_i(D_if)\eta_i,\\
 [p_i{}_\lambda f]&=D_i f,&[p_i{}_\lambda\eta_j]&=\delta_{ij}\lambda,
 &[p_i{}_\lambda p_j]&=[f_\lambda g]=0 .
\end{align*}
\[
 \mathcal V(R)\simeq_{\C} R[T^mp_i,T^m\eta_i:i=1,\ldots,n,\ m\ge0].
\]
Here $f,g\in R$ and $f_{(-1)}g=fg$. The last line is the vector-space identification given by the ordered monomial (PBW) basis. The conformal vector $L=\sum_i\np{p_i\eta_i}$ gives functions weight zero and $p_i,\eta_i$ weight one. We always put the coefficient of a momentum on its right. For rows $v,a$ and a two-form $\beta$ write
\[
 P(v,a)=\sum_i\np{p_iv_i}+\sum_j a_j\eta_j,\qquad K(\beta)_{ij}=\beta(D_i,D_j).
\]
\begin{lemma}\label{lem:local}
The mutation, monomial and gauge maps given below preserve $L$.
\begin{align*}
 z'_k=F_k/z_k &: & p'_k&=-p_k, &p'_i&=p_i+\np{p_kh_i}\quad(i\ne k),\qquad h_i=D_iF_k/F_k,\\
 z'=c z^M &: & p'&=M^{-\mathsf t}p, &\eta'&=M\eta\quad(M\in\mathrm{GL}_n(\mathbb Z)),\\
 z'=z &: &p'&=p+K(\beta)\eta, &d\beta&=0 .
\end{align*}
Every weight-preserving automorphism fixing functions is of the last form.
\end{lemma}
\begin{proof}
For mutation, $D_k h_i=0$ and $D_i h_j=D_j h_i$. Thus for $i,j\ne k$,
\[
 [p'_i{}_\lambda f]=(D_i+h_iD_k)f,\qquad
 [p'_i{}_\lambda p'_j]=\np{p_k(D_i h_j-D_j h_i)}=0,\qquad [p'_k{}_\lambda p'_i]=0 .
\]
The same substitution twice gives the identity. For a constant $M$ the bracket matrix transforms by $M^{-\mathsf t}M^{\mathsf t}=1$. Fixing functions forces the momentum symbol to be the identity. With $p'=p+G\eta$,
\[
 [p'_i{}_\lambda p'_j]=\lambda(G_{ji}+G_{ij})+
 \sum_l(D_iG_{jl}-D_jG_{il}+D_lG_{ij})\eta_l.
\]
Its vanishing is equivalent to $G=K(\beta)$ and $d\beta=0$. Wick's formula gives
\begin{equation}\label{eq:globalVirasoro}
 [L_\lambda L]=(T+2\lambda)L+\tfrac n6\lambda^3\mathbf1,\quad
 [L_\lambda f]=Tf,\quad [L_\lambda u]=(T+\lambda)u\quad (u=p_i,\eta_i).
\end{equation}
The monomial pairing is invariant. For mutation and gauge respectively,
\begin{align*}
 \eta'_k&=-\eta_k+\sum_{i\ne k}h_i\eta_i,&
 L'-L&=\sum_{i\ne k}\left(\np{(\np{p_k h_i})\eta_i}-\np{p_k(h_i\eta_i)}\right)=0,\\
 \eta'&=\eta,&L'-L&=\tfrac12\sum_{i,j}(G_{ij}+G_{ji})\eta_i\eta_j=0 .
\end{align*}
In the first line all three factors have regular mutual operator products.
\end{proof}

\subsection{The normal-ordering correction}
Write $D'=VD$, $\eta'=V^{-\mathsf t}\eta$ and $g=V^{\mathsf t}$. For a change of commuting frames put
\begin{equation}\label{eq:canonical}
 S(V)_{ir}=\sum_{p,q}(D_qV_{ip})(D_pV_{rq}),\qquad
 Q(V)=\tfrac12 S(V)V^{-\mathsf t}.
\end{equation}
Read $P(V,Q(V))$ row by row. Wick's formula gives
\[
 P(V_i,0)_{(1)}P(V_r,0)=-\sum_{p,q}(D_qV_{ip})(D_pV_{rq})=-S(V)_{ir}.
\]
Thus the double pole cancels by
\[
 -S(V)+Q(V)V^{\mathsf t}+VQ(V)^{\mathsf t}=0.
\]
This fixes a symmetric correction. We use the reference expression to compare actual maps, without assuming it preserves the simple poles. On a mutation only column $k$ varies and $D_kV_{ik}=0$, so $Q(V)=0$. A source two-form $\beta$ adds $VK(\beta)\eta$ since the target matrix is $VK(\beta)V^{\mathsf t}$.

\begin{lemma}\label{lem:composition}
For $D''=WD'$, put $h=W^{\mathsf t}$ and $U_*=WV$. Substitution of the reference expressions, in the order $D''\to D'\to D$, differs from the direct one by $\Delta\eta$, where
\begin{equation}\label{eq:trace-sign}
 \Delta=-\tfrac12 U_*K(\alpha),\qquad
 \alpha=\tr(g^{-1}dg\wedge dh\,h^{-1}).
\end{equation}
Two additional source forms $\beta,\beta'$ contribute $U_*K(\beta+\beta')\eta$, with forms pulled back to the same field.
\end{lemma}
\begin{proof}
The mode commutator $[f_{(-1)},(p_j)_{(-1)}]=-(D_jf)_{(-2)}$ and quasi-commutativity give
\begin{align*}
 \np{fP(v,0)}&=P(fv,0)-\sum_p v_pT(D_pf),\\
 \np{P(v,0)f}&=\np{fP(v,0)}+T\Big(\sum_pv_pD_pf\Big)
              =P(fv,0)+\sum_p(D_pf)Tv_p.
\end{align*}
Thus, with $Q'$ computed in the $D'$ frame,
\begin{align*}
 \Delta&=WQ(V)+Q'(W)V^{-\mathsf t}+X-Q(U_*),&
 X_{ij}&=\sum_{a,p}(D_pW_{ia})(D_jV_{ap}).
\end{align*}
Under constant changes $(D,D',D'')\mapsto(PD,RD',SD'')$,
\[
 (V,W)\mapsto(RVP^{-1},SWR^{-1}),\quad
 (\Delta,U_*K(\alpha))\mapsto(S\Delta P^{\mathsf t},SU_*K(\alpha)P^{\mathsf t}).
\]
This follows by contracting the paired indices in the preceding two formulas. Normalize $V=W=1$ at the point of evaluation. Commutativity implies
\[
 D_pW_{ia}=D_iW_{pa},\qquad D_jV_{ap}=D_aV_{jp}.
\]
Consequently
\begin{align*}
 X_{ij}&=\tr((D_iW)(D_jV)),&
 K(\alpha)_{ij}&=X_{ji}-X_{ij},\\
 S(WV)&=S(V)+S'(W)+X+X^{\mathsf t},&
 \Delta&=X-\tfrac12(X+X^{\mathsf t})=-\tfrac12K(\alpha).
\end{align*}
Finally $WVK(\beta)+WK'(\beta')V^{-\mathsf t}=U_*K(\beta+\beta')$.
\end{proof}

For later use, let $J_j$ be the logarithmic coordinate Jacobian of the $j$th chart in a common initial frame and put $A_j=J_j^{-1}dJ_j$. For a loop of elementary lifts with a final relabeling, Lemma~\ref{lem:composition} gives
\begin{equation}\label{eq:loop}
 \Omega_{\rm raw}=-\tfrac12\sum_j\tr(A_{j-1}\wedge A_j).
\end{equation}
Indeed, the tangent transitions in the $j$th composition are $J_{j-1}^{-1}$ and $J_{j-1}J_j^{-1}$, giving $\tr((-A_{j-1})\wedge(A_{j-1}-A_j))$. A constant change of frame contributes zero.

\subsection{Laurent primitives and adapted frames}
Set $\CS(M)=\tfrac13\tr((M^{-1}dM)^3)$, using exterior multiplication throughout.
\begin{lemma}\label{lem:cs}
If $R=\C[z_1^{\pm1},\ldots,z_n^{\pm1}]$ and $M\in\mathrm{GL}_N(R)$, then $\CS(M)$ has a regular algebraic primitive on $\Spec R$.
\end{lemma}
\begin{proof}
For $\theta=A^{-1}dA$, $\rho=dB\,B^{-1}$ one has $d\theta=-\theta^2$ and $d\rho=\rho^2$. Graded cyclicity gives
\begin{align}
 d\CS(A)&=-\tr(\theta^4)=0,\notag\\
 \CS(AB)-\CS(A)-\CS(B)
 &=\tr(\theta^2\rho+\theta\rho^2)=-d\tr(\theta\wedge\rho).\label{eq:product}
\end{align}
Since $\CS(M\oplus1)=\CS(M)$, the class factors through stable abelianization. The fundamental theorem for regular rings \cite[Chap.~III, \S3]{Weibel} gives
\[
 \mathrm{GL}(R)\longrightarrow K_1(R)
 \xrightarrow[\sim]{\det}\C^\times\oplus\mathbb Z^n=R^\times,\qquad
 \CS(\operatorname{diag}(u,1,\ldots,1))=\tfrac13(\dl u)^3=0 .
\]
Thus $[H]=0$ for $H=\CS(M)$. In logarithmic coordinates write $H=\sum_m z^m h_m$, with $h_m$ constant and $m^\flat=\sum_i m_i\dl z_i$. Then
\[
 h_0=0,\quad m^\flat\wedge h_m=0,\qquad
 m^\flat(v_m)=1\ \Longrightarrow\ m^\flat\wedge\iota_{v_m}h_m=h_m\quad(m\ne0).
\]
It follows that $B_H=\sum_{m\ne0}z^m\iota_{v_m}h_m$ satisfies $dB_H=H$.
\end{proof}

Fix an acyclic seed $s$ with exchange partners $y_i$. By \cite[Corollary~1.21]{BFZ},
\begin{equation}\label{eq:ci}
 \A=\C[x_1,\ldots,x_n,y_1,\ldots,y_n]/(f_1,\ldots,f_n),\qquad
 f_i=x_i y_i-F_i(x).
\end{equation}
The $n$ equations have height $n$. On $U$ the Jacobian $J=(\partial f_i/\partial(x,y))$ therefore gives
\[
 0\longrightarrow T_U\longrightarrow\mathcal O_U^{2n}
 \xrightarrow{J}\mathcal O_U^n\longrightarrow0.
\]
On $T_\tau$ let $E_\tau$ have columns $D_{\tau,i}(x,y)^{\mathsf t}$ and choose $JS_\tau=I_n$. Such $S_\tau$ exists over $R_\tau$ since the target is free. Put
\begin{equation}\label{eq:adapted}
 M_\tau=(E_\tau\ S_\tau),\qquad P_\tau=M_\tau^{-1},\quad
 A_\tau=P_\tau^{-1}dP_\tau,\qquad dB_\tau=\CS(P_\tau).
\end{equation}
The columns of $E_\tau$ form a basis of $\ker J$, so $M_\tau\in\mathrm{GL}_{2n}(R_\tau)$ and Lemma~\ref{lem:cs} applies. For $D_\sigma=VD_\tau$,
\begin{equation}\label{eq:block}
 G_{\tau\sigma}=P_\tau P_\sigma^{-1}
 =\begin{pmatrix}V^{\mathsf t}&*\\0&I_n\end{pmatrix}.
\end{equation}
In traces of products of logarithmic derivatives only the tangent block contributes.

\begin{theorem}\label{thm:correction}
Define
\begin{equation}\label{eq:omega}
 C_{\tau\sigma}=\tr(A_\tau\wedge A_\sigma)+B_\tau-B_\sigma,\qquad
 \omega_{\tau\sigma}=\tfrac12 C_{\tau\sigma}.
\end{equation}
On $S_{\tau\sigma}$ the coordinate substitution and
\begin{equation}\label{eq:endpoint}
 \Phi_{\tau\sigma}(p_{\sigma,i})=
 \sum_j\np{p_{\tau,j}V_{ij}}+
 \sum_j\big[Q(V)+VK(\omega_{\tau\sigma})\big]_{ij}\eta_{\tau,j}
\end{equation}
give conformal isomorphisms satisfying $\Phi_{\tau\sigma}\Phi_{\sigma\rho}=\Phi_{\tau\rho}$. For an edge at $k$ one has
\begin{equation}\label{eq:momentum}
 V_k=-e_k,\qquad V_i=e_i+h_i e_k\quad(i\ne k),\qquad Q(V)=0,\quad d\omega_{\tau\sigma}=0 .
\end{equation}
\end{theorem}
\begin{proof}
Abbreviate $\eta_{ij}^{*}=\tr(A_i\wedge A_j)$ for chart indices $i,j$. Equations~\eqref{eq:product} and \eqref{eq:block} yield
\begin{align*}
 dC_{ij}&=\CS(P_i)-\CS(P_j)+d\eta_{ij}^{*}=\CS(G_{ij}),\\
 G_{ij}^{-1}dG_{ij}&=P_j(A_i-A_j)P_j^{-1},\\
 dG_{jk}G_{jk}^{-1}&=P_j(A_j-A_k)P_j^{-1},\\
 \alpha_{ijk}&=\tr((A_i-A_j)\wedge(A_j-A_k))
 =\eta_{ij}^{*}+\eta_{jk}^{*}-\eta_{ik}^{*}
 =C_{ij}+C_{jk}-C_{ik}.
\end{align*}
For a mutation in slot $k$, $g=V^{\mathsf t}=g^{-1}$ and $g^{-1}dg=-e_k^{\mathsf t}\,dh$ in row notation. Since $h_k=0$, $(g^{-1}dg)^2=0$. Thus $dC_{ij}=0$ on edges, and Lemma~\ref{lem:local} applies there.

Along any path $i\leadsto k$ use Lemma~\ref{lem:composition} inductively over $\mathcal F$. At the last step,
\[
 Q(WV)+\tfrac12 WVK(C_{ij}+C_{jk}-\alpha_{ijk})
 =Q(WV)+\tfrac12 WVK(C_{ik}).
\]
For arbitrary endpoints $C_{ik}$ need not be closed. The calculation uses only compositions of genuine edge isomorphisms. Since
\[
 V^{\pm1}\in\operatorname{Mat}_n(S_{ik}),\quad D_{i,a}S_{ik}\subset S_{ik},
 \qquad C_{ik}\in\Omega^2(S_{ik}),
\]
both the map and its reverse are regular on the full overlap. Injectivity of the ordered monomial expansion into the generic model restricts the inverse, cocycle and conformal identities to these rings.
\end{proof}

\begin{corollary}\label{cor:matrixgauge}
For fixed $s$, different splittings and primitives in \eqref{eq:adapted} give gauge-equivalent sheaves.
\end{corollary}
\begin{proof}
Double the cover, using both choices. Between two copies of $T_\tau$,
\[
 g=I_n,\quad Q(I_n)=0,\quad
 b_\tau=\tfrac12\big(\tr(A_\tau\wedge\widetilde A_\tau)+B_\tau-\widetilde B_\tau\big),
 \quad 2db_\tau=\CS(M_\tau^{-1}\widetilde M_\tau)=0.
\]
The mixed triple identity gives $\Phi_{\tau\sigma}\Phi_{\sigma\widetilde\sigma}
=\Phi_{\tau\widetilde\tau}\Phi_{\widetilde\tau\widetilde\sigma}$.
\end{proof}

\section{A finite intersection for global fields}\label{sec:globaltest}
\subsection{Regularity in codimension one}
The following two observations will also apply to lifts constructed directly from flips.
\begin{lemma}\label{lem:divisorialcriterion}
Suppose regular adjacent lifts with regular inverses have path-independent rational composites.
\begin{enumerate}
\item[(i)] A transition extends to $T_\tau\cap T_\sigma$ if, for each height-one prime of $S_{\tau\sigma}$, some path from $\tau$ to $\sigma$ uses only variables outside that prime.
\item[(ii)] Once the transitions are regular on all overlaps, any subfamily of tori containing all codimension-one points of $U$ computes global sections in every weight. A gauge equivalence on that subfamily extends uniquely to $U$.
\end{enumerate}
\end{lemma}
\begin{proof}
For (i), take an ordered monomial coefficient $f$ of the image of a generator or its inverse image. Along a path avoiding $P$,
\[
 z_{\nu,j}^{\pm1}\in(S_{\tau\sigma})_P,\qquad
 D_i(a/b)=(bD_i a-aD_i b)/b^2\in(S_{\tau\sigma})_P\quad(b\notin P).
\]
Path independence and normality imply $f\in\bigcap_{\operatorname{ht}P=1}(S_{\tau\sigma})_P=S_{\tau\sigma}$.

For (ii), let $W$ be the indicated union. On a remaining torus $T$ the ordered coefficients of a rational section regular on $W$ lie in
\[
 \mathcal O(T\cap W)=\bigcap_{P\in T^{(1)}}\mathcal O_{T,P}=\mathcal O(T).
\]
The same argument applies to the coefficients of a gauge transported to $T\cap W$. Closedness and the intertwining identities persist by injectivity into $\mathcal F$.
\end{proof}

\begin{theorem}\label{thm:global}
Let $\A$ be a coefficient-free complex cluster algebra of rank $n$ with an acyclic seed $s=(\mathbf x,B)$.
\begin{enumerate}
\item[(i)] The logarithmic free fields glue to a conformal sheaf of chiral differential operators $\mathcal D_s$ on $U$. The transition from $\sigma$ to $\tau$ is given by \eqref{eq:endpoint} on $T_\tau\cap T_\sigma$. The auxiliary choices for $s$ change the sheaf only by seed gauges.
\item[(ii)] For $V=\Gamma(U,\mathcal D_s)$ one has $c(V)=2n$ and $V_0=\A$ under the $(-1)$-product. Let $T_I$ be obtained from $s$ by mutating at pairwise nonadjacent vertices $I$. Then
\[
 V_r=\bigcap_{I\in\mathcal I_s}\Gamma(T_I,\mathcal D_s)_r\qquad(r\ge0),
\]
inside the generic free-field algebra. Here $\mathcal I_s$ consists of $\varnothing$ and the independent sets $I$ such that $\operatorname{rank}_{\mathbb Q} B_{*,I}=1$ and $I=\{i:x_i(p)=0\}$ for some $p\in X$.
\end{enumerate}
\end{theorem}
\begin{proof}
Part (i) follows from Theorem~\ref{thm:correction} and Corollary~\ref{cor:matrixgauge}. The open set $U$ is quasi-compact by \eqref{eq:ci}. A finite subcover gives the grading. By \eqref{eq:globalVirasoro} and \cite{Muller},
\[
 c=2n,\qquad V_0=\Gamma(U,\mathcal O_U)=\bigcap_\tau R_\tau=\U=\A.
\]
For a point of $X$ put $I=\{i:x_i=0\}$. Along an arrow $i\to j$,
\[
 i,j\in I\ \Longrightarrow\ 0=F_j=\prod_{j\to k}x_k^{-B_{kj}}
 \ \Longrightarrow\ \exists\,k\in I,\ j\to k .
\]
Iteration contradicts acyclicity. Thus $I$ is independent \cite{MullerLocal,GELS}. For $b_i=B_{I^c,i}$ elimination in \eqref{eq:ci} gives the stratum
\begin{align*}
 X_I&\simeq Z_I\times\mathbb A^{I},&
 Z_I&=\{x\in(\C^\times)^{I^c}:x^{b_i}=-1\ (i\in I)\},\\
 y_j&=F_j/x_j\quad(j\notin I),&
 (y_i)_{i\in I}&\text{ are free}.
\end{align*}
A nonempty $Z_I$ is a translate of the kernel of a torus homomorphism \cite[\S3]{LamSpeyerII}. With $d_I=\operatorname{rank}_{\mathbb Q}(b_i:i\in I)$,
\[
 \dim X_I=n-d_I,\qquad
 X_I\setminus T_I=\bigcup_{i\in I}\{y_i=0\}\cap X_I,\qquad
 \dim(X_I\setminus T_I)\le n-d_I-1 .
\]
For $I\ne\varnothing$ nonemptiness forces $d_I\ge1$. Hence
$\operatorname{codim}_X(X\setminus\bigcup_{I\in\mathcal I_s}T_I)\ge2$.
Apply Lemma~\ref{lem:divisorialcriterion}(ii).
\end{proof}

On a Dynkin tree, distinct proportional columns have the same set of neighbours. Two common neighbours would give a cycle, so the vertices are leaves incident to one vertex. Counting subsets of such leaves in addition to the empty set and the singletons gives
\[
\begin{array}{l|c}
\text{underlying Dynkin diagram of the acyclic seed}&
 \text{upper bound on }|\mathcal I_s|\\\hline
 A_n,B_n,C_n\ (n\ne3),\ E_6,E_7,E_8,\ F_4,G_2 & n+1\\
 A_3,B_3,C_3,\ D_n\ (n\ge5)&n+2\\
 D_4&1+4+\binom32+\binom33=9 .
\end{array}
\]
An empty stratum contributes no chart. In positive weight one tests Laurent coefficients \emph{after} applying \eqref{eq:endpoint}.

\subsection{Simultaneous mutations at independent vertices}
\begin{proposition}\label{prop:cube}
The splittings on all $T_I$ for independent $I$ can be chosen simultaneously so that the transition from $T_I$ to the initial frame has
\begin{equation}\label{eq:cube}
 Q(V_I)=0,\qquad \omega_{\varnothing I}=-\sum_{i\in I}\dl x_i\wedge\dl y_i.
\end{equation}
\end{proposition}
\begin{proof}
Write $z_i=y_i$ on $I$ and $z_i=x_i$ off $I$. Order ambient columns by $z$ and then by the complementary coordinates $u$, keeping the original indices in each block. Use the ambient covectors $\dl z_i$ above the rows of $J$. With $D=\operatorname{diag}(z)$,
\[
 P_I=\begin{pmatrix}D^{-1}&0\\ R&H\end{pmatrix},\quad
 R=\partial_z f,\quad H=\partial_u f=D+N,\quad
 N_{ji}=\begin{cases}-\partial_{x_i}F_j&i\in I,\ j\notin I,\\0&\text{otherwise}.\end{cases}
\]
In particular $P_I E_I=\binom{1}{0}$ in block notation. The support of $N$ gives
\[
 A_I=\begin{pmatrix}-D^{-1}dD&0\\
 H^{-1}(dR+R D^{-1}dD)&H^{-1}dH
 \end{pmatrix},\qquad \tr(A_I^3)=0 .
\]
Indeed $H$ is triangular after ordering $I$ first, and diagonal one-forms cube to zero. Take $B_I=0$. Return to the common ambient order. Off the diagonal, $A_\varnothing$ has only entries $(y_j,x_i)$. In the reverse positions $A_I$ can contribute only for $i=j\in I$, since row $i$ of $H^{-1}$ is then $e_i/y_i$ and $F_i$ is independent of $x_I$. In those positions,
\[
 (A_\varnothing)_{y_i,x_i}=dF_i/x_i^2,\qquad
 (A_I)_{x_i,y_i}=dF_i/y_i^2.
\]
Their wedge vanishes. The diagonal pair at $(x_i,y_i)$ changes from $(-q_i,q_i)$ to $(q'_i,-q'_i)$ with $q_i=\dl x_i$, $q'_i=\dl y_i$. Thus
\[
 \tfrac12\tr(A_\varnothing\wedge A_I)
 =\tfrac12\sum_{i\in I}(-q_i\wedge q'_i-q_i\wedge q'_i).
\]
Only columns in $I$ of $V_I$ vary, and $D_i V_I=0$ for $i\in I$. Now use \eqref{eq:canonical}.
\end{proof}

For example, at a single mutation write $h_i=D_iF_k/F_k$. Formula~\eqref{eq:cube} gives
\[
 p'_k=-p_k+\sum_j h_j\eta_j,\qquad
 p'_i=p_i+\np{p_kh_i}-h_i\eta'_k\quad(i\ne k).
\]
Section~\ref{sec:exceptional} illustrates the terms $-h_i\eta'_k$ at a branching vertex.

\subsection{Symbols and strong generation}\label{sec:globalsymbols}
For any of the resulting sheaves $\mathcal D$, the weight-one symbol and its kernel are
\[
 \rho(P(v,a))=\sum_i v_iD_i,\qquad \ker\rho=\Omega^1,\qquad
 g\,df\longmapsto g_{(-1)}Tf .
\]
Taking cohomology of $0\to\Omega^1_U\to\mathcal D_1\to T_U\to0$ as sheaves of complex vector spaces gives
\[
 0\longrightarrow\Gamma(U,\Omega^1_U)\longrightarrow V_1
 \xrightarrow{\rho}\operatorname{Der}_{\C}\A\longrightarrow H^1(U,\Omega_U^1),
 \qquad \rho(a_{(0)}b)=[\rho(a),\rho(b)].
\]
Here $\Gamma(U,T_U)=\operatorname{Der}_\C\A$ by localization and $\Gamma(U,\mathcal O_U)=\A$.

\begin{theorem}\label{thm:symbols}
On a smooth base $Y$ carrying one of these sheaves $\mathcal D$, let $F_p$ be spanned locally by PBW monomials with at most $p$ momentum factors, counting derivatives. Write $J_\infty(T^*Y)$ for the space of formal arcs in the cotangent bundle of $Y$, and let $\pi_\infty:J_\infty(T^*Y)\to Y$ be evaluation at $0$ followed by the bundle projection. Then
\begin{equation}\label{eq:symbol-sheaf}
 \operatorname{gr}_F\mathcal D
 \cong(\pi_\infty)_*\mathcal O_{J_\infty(T^*Y)}
\end{equation}
as sheaves of vertex Poisson algebras. If $Y$ is affine, then
\begin{equation}\label{eq:global-symbols}
 \operatorname{gr}_F\Gamma(Y,\mathcal D)
 \cong\C[J_\infty(T^*Y)] .
\end{equation}
In the affine case, algebra generators of $\C[Y]$, together with weight-one lifts of any finite $\C[Y]$-module generating set of $\operatorname{Der}_{\C}(\C[Y])$, strongly generate $\Gamma(Y,\mathcal D)$.
\end{theorem}
\begin{proof}
Write $\xi_i=\sigma_1(p_i)$. Each singular contraction removes at least one momentum, so
\[
 (F_p)_{(m)}F_q\subset F_{p+q-\mathbf{1}_{m\ge0}},\qquad
 \{\xi_i{}_\lambda z_j\}=\delta_{ij}z_j,\qquad
 \{\xi_i{}_\lambda\xi_j\}=\{z_i{}_\lambda z_j\}=0 .
\]
The induced vertex Poisson bracket \cite{LiFilt} and the ordered basis give
\[
 \operatorname{gr}_F\mathcal V(R)=R[T^kz_i,T^m\xi_i:k\ge1,\ m\ge0],
 \qquad \xi'=V\xi,\qquad \sigma_1(L)=\sum_i\xi_i z_i^{-1}Tz_i.
\]
These are precisely the cotangent coordinate changes and their derivatives. In ordinary coordinates replace $D_i,\eta_i$ by $\partial_{z_i},Tz_i$. This gives \eqref{eq:symbol-sheaf}.

On affine $Y$, set $F_{p,r}=(F_p\mathcal D)_r$, $G_{p,r}=(\operatorname{gr}_p\mathcal D)_r$. Each $G_{p,r}$ is quasi-coherent. Induction from $F_{-1,r}=0$ gives
\[
 0\to F_{p-1,r}\to F_{p,r}\to G_{p,r}\to0
 \quad\Longrightarrow\quad
 \begin{cases}
 H^i(Y,F_{p,r})=0 &(i>0),\\
 \Gamma(F_{p,r})/\Gamma(F_{p-1,r})=\Gamma(G_{p,r}).
 \end{cases}
\]
This proves \eqref{eq:global-symbols}. Since
$\C[T^*Y]=\operatorname{Sym}_{\C[Y]}\operatorname{Der}_\C\C[Y]$,
the indicated symbols differentially generate the arc algebra. For $a\in F_p$ express $\sigma_p(a)$ as a differential polynomial $P$ in them. Its normally ordered lift satisfies $a-\widehat P\in F_{p-1}$. Induction proves the assertion.
\end{proof}

\begin{corollary}\label{cor:finite-strong}
In types $A_n$ with $n\not\equiv3\pmod4$, and in $E_6,E_8,B_2=C_2,G_2$, the global algebra in Theorem~\ref{thm:global} is strongly generated by at most $4n$ fields of weights zero and one. In the three connected rank-two types one may take at most six.
\end{corollary}
\begin{proof}
For the indicated $A_n$ use \cite[Theorem~3.11]{BM}, and for $E_6,E_8$ use Corollary~\ref{cor:evenAcomparison} below. In these cases $U=X$. For $B_2,G_2$ Corollary~\ref{cor:ranktwoextension} and coefficientwise extension across the missing point give $\Gamma(U,\mathcal D)=\Gamma(X,\mathcal D)$. On the smooth affine $X$, choose $JS=I_n$. Then
\[
 \C[X]=\C[x_i,y_i:1\le i\le n]/(f_i),\qquad
 \operatorname{Der}_\C\A=\ker J=\operatorname{im}(I_{2n}-SJ).
\]
Theorem~\ref{thm:symbols} gives $2n+2n$ generators.

For $A_2,B_2=C_2,G_2$, eliminate $x$ by $x=yv-1$ in the acyclic equations $xu=1+y^d$, $yv=1+x$, where $d=1,2,3$, respectively. Thus
\[
 \C[X]=\C[y,u,v]/(F),\qquad F=(yv-1)u-1-y^d,
\]
\[
 yF_y+d\,u F_u-vF_v=d\pmod F.
\]
Put $g=(F_y,F_u,F_v)$ and $s=(y/d,u,-v/d)^{\mathsf t}$, so $gs=1$. For any $w\in\ker g$,
\[
 w=\sum_{i<j}(s_iw_j-s_jw_i)(g_i e_j-g_j e_i).
\]
Lift these three tangent vectors and adjoin $y,u,v$.
\end{proof}

\section{Surface flips and gauge equivalence}\label{sec:finiteexplicit}
In types $A$ and $D$ the exchange graph is the one-skeleton of the generalized associahedron \cite{FZII,FZass,CFZ}. Its two-faces are squares and pentagons. Since the two-skeleton is simply connected, reversal and the face identities imply rational path independence. Regularity on full overlaps will follow from Section~\ref{sec:avoid}.

\subsection{Weighted polygon flips}\label{sec:polygon}
\begin{figure}[htbp]
\centering
\begin{tikzpicture}[scale=1.05]
\foreach \name/\angle in {A/135,B/45,C/-45,D/-135}{\coordinate (\name) at (\angle:1.7);\fill (\name) circle (1.4pt);\node at (\angle:1.98){$\name$};}
\draw[gray,dashed] (0,0) circle (1.7);
\draw (A)--node[below]{$y_0$}(B)--node[left]{$y_1$}(C)--node[above]{$y_2$}(D)--node[right]{$y_3$}(A);
\draw[blue,thick] (A)--node[above right]{$x$}(C);
\draw[red,dashed] (B)--node[below right]{$x'$}(D);
\node at (0,2.0){$\ell_0$};\node at (2.05,0){$\ell_1$};
\node at (0,-2.0){$\ell_2$};\node at (-2.05,0){$\ell_3$};
\end{tikzpicture}
\caption{Flip quadrilateral $ABCD$. Dashed arcs mark boundary intervals of lengths $\ell_j$.}\label{fig:Aquad}
\end{figure}
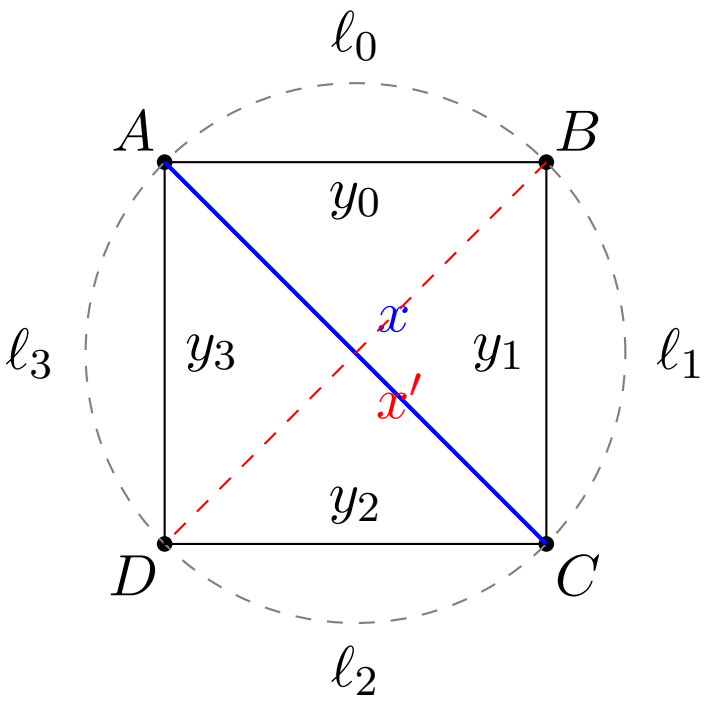

Consider a triangulated $(n+3)$-gon. Give the boundary edges complex weights $\mu_j$ of sum one. In a cyclic quadrilateral $ABCD$, set $x=x_{AC}$, $x'=x_{BD}$, and let $y_0,\ldots,y_3$ be the consecutive sides. Put
\[
 xx'=y_0y_2+y_1y_3,\quad O=\dl x,\quad N=\dl x',\quad e_j=\dl y_j .
\]
Let $\lambda_j$ be the sum of the weights along the polygon boundary between successive vertices of the quadrilateral. Set $c_j=-1+2(\lambda_j-\lambda_{j+2})$ and $\delta=\lambda_0-\lambda_1+\lambda_2-\lambda_3$, with indices modulo four. The edge correction is
\begin{equation}\label{eq:mainform}
 S_\mu=-O\wedge N+\tfrac12(N-O)\wedge\sum_j c_je_j
              +\tfrac{\delta}{2}\sum_j e_j\wedge e_{j+1}.
\end{equation}
For uniform weights, $\lambda_j=\ell_j/(n+3)$, where $\ell_j$ counts the boundary edges on the corresponding interval in Figure~\ref{fig:Aquad}. The cyclic order is chosen so that $AC$ is the old diagonal. A shift by two vertices preserves the correction and a shift by one reverses the flip.

Boundary variables are $1$ in type $A$. We keep them independent during the face calculation so that the formula also applies after cutting a punctured polygon.

\begin{lemma}\label{lem:rawpent}
For five cyclic sides $a,b,c,d,e$ and diagonals $(x,y)=(x_{02},x_{03})$, set
\[
 X=\frac{d\,x}{ce},\qquad Y=\frac{by}{ac},\qquad
 S=1+X+Y,\qquad C=\frac{XY}{(1+X)(1+Y)S}.
\]
The elementary lifts have defect $C\,\dl X\wedge\dl Y$. With equal weights on the five sides the corrections in \eqref{eq:mainform} sum to its negative.
\end{lemma}
\begin{proof}
In cyclic exchange order put
\[
 (Z_0,\ldots,Z_4)=\left(X,Y,\frac{1+Y}{X},\frac S{XY},\frac{1+X}{Y}\right),\qquad
 (m_0,\ldots,m_4)=\left(\frac{ce}d,\frac{ac}b,\frac{ad}e,\frac{bd}c,\frac{be}a\right).
\]
Ptolemy gives the five diagonals $u_i=m_iZ_i$ with $u_0=x$, $u_1=y$. The monomial changes contribute zero to \eqref{eq:trace-sign}. Write $q_i=\dl Z_i$ and $J_i$ for the matrix with rows $q_i,q_{i+1}$ in the basis $q_0,q_1$. From $Z_{i-1}Z_{i+1}=1+Z_i$ we get
\[
 q_{i+1}=h_iq_i-q_{i-1},\qquad
 h_i=Z_i/(1+Z_i),\quad dh_i=h_i(1-h_i)q_i,\quad \det J_i=1 .
\]
For $A_i=J_i^{-1}dJ_i$, substitution gives, in order $i=1,\ldots,5$,
\[
 \tr(A_{i-1}\wedge A_i)
 =-\frac C S\,(0,1+X,X+Y,1+Y,0)_i\,q_0\wedge q_1 .
\]
The entries in parentheses sum to $2S$, proving the first assertion by \eqref{eq:loop}.

For the second assertion, let $(b_i)_{i=0}^4=(a,d,b,e,c)$ and $B_i=\dl b_i$, with indices modulo five. The flip $u_i\to u_{i+2}$ has data
\begin{align*}
 (y_0,y_1,y_2,y_3)&=(b_i,b_{i+2},b_{i-1},u_{i+1}),&
 \dl u_i&=q_i+B_{i-1}+B_{i-2}-B_{i+1},\\
 5(c_0,c_1,c_2,c_3)&=(-5,-7,-5,-3),&5\delta&=-1 .
\end{align*}
In the cyclic sum of \eqref{eq:mainform}, the coefficients of $q_i\wedge B_{i+j}$ and $B_i\wedge B_{i+j}$ cancel by reindexing. Since $q_i\wedge q_{i+1}=q_0\wedge q_1$,
\begin{align*}
 \sum_i S_{\mu,i}
 &=\sum_i\left(-q_i\wedge q_{i+2}+\tfrac35q_i\wedge q_{i+1}\right)
 =\left(3-\sum_i h_i\right)q_0\wedge q_1,\\
 \sum_i h_i
 &=\frac X{1+X}+\frac Y{1+Y}+\frac{1+Y}{S}
   +\frac S{(1+X)(1+Y)}+\frac{1+X}{S}=3+C .
\end{align*}
This retains all five exterior directions.
\end{proof}

\begin{proposition}\label{prop:polygon}
Formula~\eqref{eq:mainform} defines rationally compatible conformal lifts. If $\mu'_j-\mu_j=v_{j+1}-v_j$, then $S_{\mu'}-S_\mu=G_\sigma-G_\tau$ for a flip $\tau\to\sigma$, where
\begin{equation}\label{eq:vertexpotential}
 G_\tau=2\sum_{(a,b,c)\in\tau}\ \sum_{\rm cyc}v_a(q_{ab}-q_{ac})\wedge q_{bc},
 \qquad q_{ab}=\dl x_{ab}.
\end{equation}
The outer sum is over cyclically oriented triangles.
\end{proposition}
\begin{proof}
All factors are logarithmic differentials of units on the adjacent overlap. Reversal sends $(O,N,\delta)$ to $(N,O,-\delta)$ and cyclically shifts the sides, so $S_{\bar e}=-S_e$. On a square the two flips act in distinct quadrilaterals. Thus $D_iF_j=D_jF_i=0$ and both sums of corrections agree.

For the gauge identity all unchanged triangles cancel. By linearity and reversal it suffices to take $v_A=1$ with the other potentials zero. Write $(a,b,c,d)=(e_0,e_1,e_2,e_3)$. Then
\begin{align*}
 \Delta S&=(N-O)\wedge(-a-b+c+d)
 -(a\wedge b+b\wedge c+c\wedge d+d\wedge a),\\
 \Delta G&=2\big[(a-d)\wedge N-(a-O)\wedge b-(O-d)\wedge c\big],\\
 \Delta S-\Delta G&=(O+N-b-d)\wedge(a+c-b-d)=0 .
\end{align*}

Indeed $O+N-b-d=\frac{y_0y_2}{xx'}(a+c-b-d)$. Every change of weights of sum zero is a cyclic difference, so the gauges cover all choices.

Thus the sum around any pentagon is independent of its five interval weights. Lemma~\ref{lem:rawpent} proves the identity for equal weights, hence for all weights.

Frozen monomial substitutions, including specialization to $1$, preserve this identity. Indeed the logarithmic Jacobian and its derivative have blocks
\[
 J=\begin{pmatrix}A&B\\0&1\end{pmatrix},\qquad
 J^{-1}dJ=\begin{pmatrix}A^{-1}dA&A^{-1}dB\\0&0\end{pmatrix}.
\]
Only the active block enters \eqref{eq:loop}, and it pulls back under the substitution.
\end{proof}

\subsection{Cutting a tagged radius}\label{sec:taggedconstruction}

We use the tagged-arc model of a once-punctured $n$-gon, with boundary vertices indexed by $\mathbb Z/n\mathbb Z$ \cite{FST,FT}. Boundary segments have value $1$. Write $r_i$ for the plain radius, $s_i$ for the notched radius, and $A_{i,\ell}$ for the peripheral arc cutting off the unpunctured boundary interval from $i$ to $i+\ell$, where $2\leq\ell\leq n-1$.

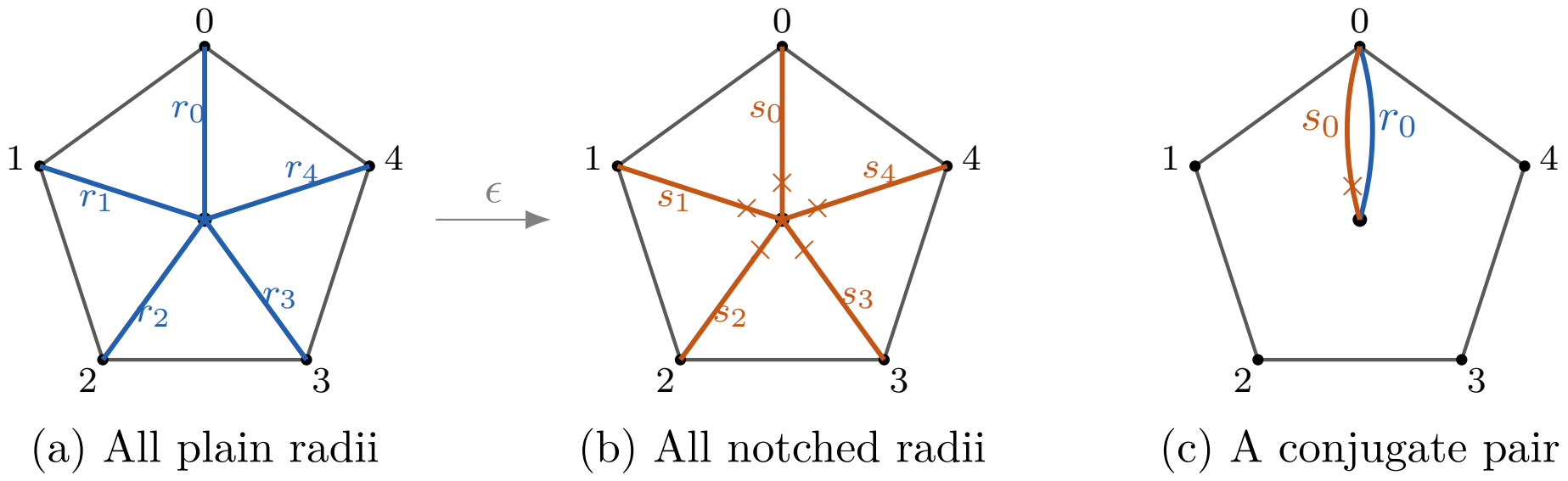
\begin{figure}[htbp]\centering
\begin{adjustbox}{max width=\linewidth}
\begin{tikzpicture}[font=\small]
\def\rad{1.35}
\begin{scope}[xshift=-4.5cm]
 \puncturedfive
 \foreach \i in {0,...,4}{\draw[plainarc] (p)--(v\i);
 \node[text=plaincolor] at ({98+72*\i}:0.85) {\scriptsize$r_\i$};}
 \node at (0,-1.8) {(a) All plain radii};
\end{scope}
\begin{scope}
 \puncturedfive
 \foreach \i in {0,...,4}{\draw[tagarc] (p)--(v\i);
 \coordinate (t\i) at ({90+72*\i}:0.29);\tagmark{t\i}
 \node[text=tagcolor] at ({98+72*\i}:0.85) {\scriptsize$s_\i$};}
 \node at (0,-1.8) {(b) All notched radii};
\end{scope}
\begin{scope}[xshift=4.5cm]
 \puncturedfive
 \draw[plainarc] (v0)..controls (0.16,0.85) and (0.10,0.35)..(p);
 \draw[tagarc] (v0)..controls (-0.16,0.85) and (-0.10,0.35)..(p);
 \coordinate (t) at (-0.055,0.26);\tagmark{t}
 \node[text=plaincolor] at (0.30,0.75) {$r_0$};
 \node[text=tagcolor] at (-0.30,0.75) {$s_0$};
 \node at (0,-1.8) {(c) A conjugate pair};
\end{scope}
\draw[-{Latex[length=2mm]},gray] (-2.7,0)--(-1.8,0) node[midway,above] {$\epsilon$};
\end{tikzpicture}
\end{adjustbox}
\caption{Tagged radii in a punctured pentagon. A cross marks a notch at the puncture.}\label{fig:tags}
\end{figure}

There are $2n+n(n-2)=n^2$ variables. Figure~\ref{fig:tags} shows the three tag configurations. Here $\epsilon$ interchanges all tags at the puncture.

In the all-plain radius chart the formulas are
\begin{equation}\label{eq:radius}
 Q=\sum_{j\in\mathbb Z/n\mathbb Z}\frac1{r_jr_{j+1}},\qquad
 s_i=r_iQ,\qquad
 A_{i,\ell}=r_ir_{i+\ell}\sum_{j=i}^{i+\ell-1}\frac1{r_jr_{j+1}}.
\end{equation}
Indices in the last sum follow the specified cyclic interval. In particular $A_{i,1}=1$ denotes a boundary segment. A conjugate pair $r_i,s_i$ is compatible. Radii at distinct boundary vertices are compatible only when their puncture tags agree.

These formulas follow by iterating Ptolemy along the boundary interval, using $A_{i,1}=1$ and the loop identity $A_{i,n}=r_i s_i$ \cite{FT}.

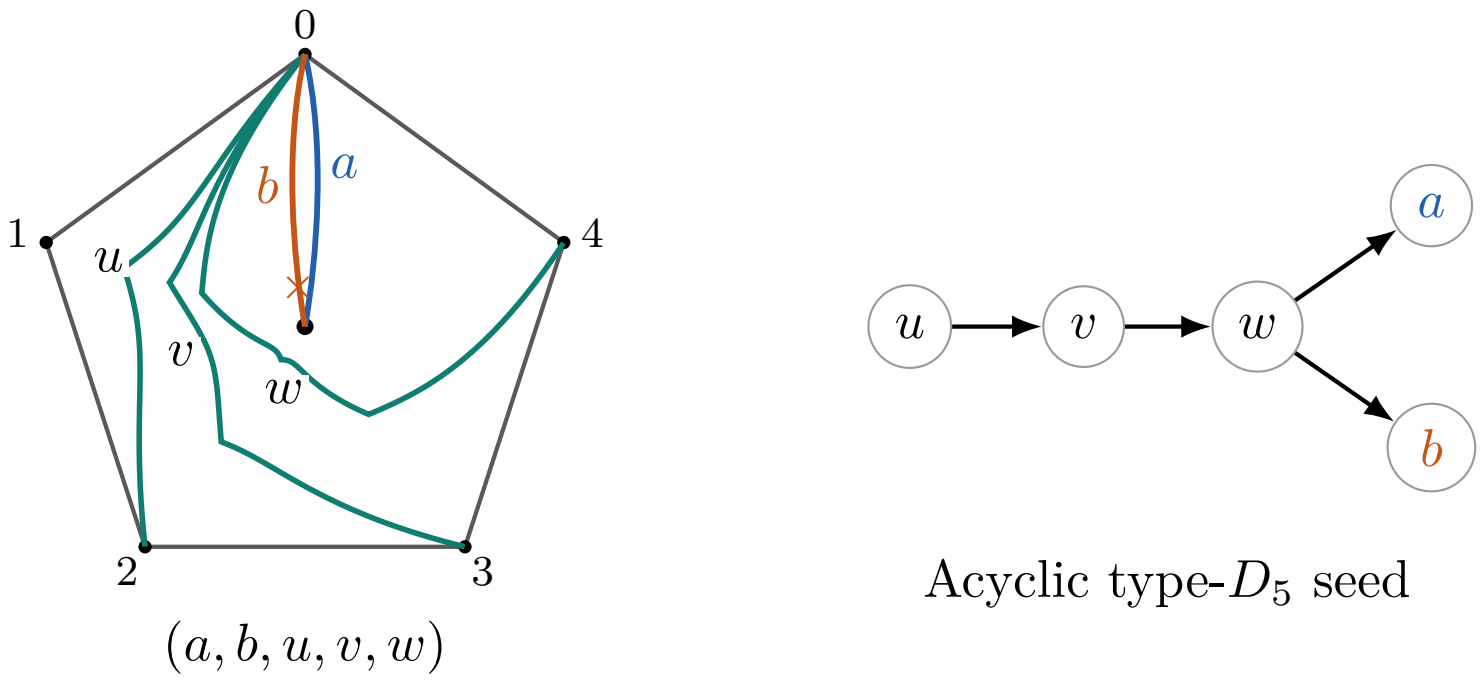
\begin{figure}[htbp]\centering
\begin{adjustbox}{max width=\linewidth}
\begin{tikzpicture}[font=\small]
\begin{scope}[xshift=-3.6cm]
 \def\rad{1.8}\puncturedfive
 \arcplot{2}{0.30}{peripheralarc}
 \arcplot{3}{0.55}{peripheralarc}
 \arcplot{4}{0.85}{peripheralarc}
 \draw[plainarc] (v0)..controls (0.14,1.2) and (0.08,0.45)..(p);
 \draw[tagarc] (v0)..controls (-0.14,1.2) and (-0.08,0.45)..(p);
 \coordinate (t) at (-0.045,0.26);\tagmark{t}
 \node[text=plaincolor] at (0.26,1.06) {$a$};
 \node[text=tagcolor] at (-0.25,0.94) {$b$};
 \node[fill=white,inner sep=1pt] at (-1.30,0.44) {$u$};
 \node[fill=white,inner sep=1pt] at (-0.82,-0.18) {$v$};
 \node[fill=white,inner sep=1pt] at (-0.14,-0.43) {$w$};
 \node at (0,-2.12) {$(a,b,u,v,w)$};
\end{scope}
\begin{scope}[xshift=0.4cm]
 \node[qvertex] (u) at (0,0) {$u$};
 \node[qvertex] (v) at (1.15,0) {$v$};
 \node[qvertex] (w) at (2.30,0) {$w$};
 \node[qvertex,text=plaincolor] (a) at (3.45,0.8) {$a$};
 \node[qvertex,text=tagcolor] (b) at (3.45,-0.8) {$b$};
 \draw[quiver] (u)--(v);\draw[quiver] (v)--(w);
 \draw[quiver] (w)--(a);\draw[quiver] (w)--(b);
 \node[align=center] at (1.7,-1.7) {Acyclic type-$D_5$ seed};
\end{scope}
\end{tikzpicture}
\end{adjustbox}
\caption{Tagged $D_5$ fan and quiver (up to simultaneous reversal), with $(a,b,u,v,w)=(r_0,s_0,A_{0,2},A_{0,3},A_{0,4})$.}\label{fig:fan}
\end{figure}

\begin{figure}[htbp]\centering
\begin{adjustbox}{max width=\linewidth}
\begin{tikzpicture}[font=\small]
\foreach \shift/\old in {-3.2/1,3.2/0}{
\begin{scope}[xshift=\shift cm]
 \coordinate (l) at (-1.5,0);\coordinate (r) at (1.5,0);\coordinate (p) at (0,0);
 \draw[peripheralarc] (l)..controls (-0.8,1.15) and (0.8,1.15)..(r);
 \draw[boundary] (l)..controls (-0.8,-1.15) and (0.8,-1.15)..(r);
 \fill (l) circle (1.3pt);\fill (r) circle (1.3pt);\fill(p) circle (1.6pt);
 \node[left] at(l) {$0$};\node[right] at(r) {$4$};
 \node[above] at(0,0.86) {$w$};\node[below] at(0,-0.86) {$1$};
 \ifnum\old=1
  \draw[plainarc] (l)..controls (-1,0.17) and (-0.35,0.17)..(p);
  \draw[tagarc] (l)..controls (-1,-0.17) and (-0.35,-0.17)..(p);
  \coordinate(t) at(-0.25,-0.075);\tagmark{t}
  \node[text=plaincolor] at(-0.75,0.34) {$a=r_0$};
  \node[text=tagcolor] at(-0.75,-0.36) {$b=s_0$};
 \else
  \draw[tagarc] (l)--(p)--(r);
  \coordinate(t) at(-0.25,0);\tagmark{t}\coordinate(t) at(0.25,0);\tagmark{t}
  \node[text=tagcolor] at(-0.75,-0.28) {$b=s_0$};
  \node[text=tagcolor] at(0.75,-0.28) {$t=s_4$};
 \fi
 \fill (p) circle (1.6pt);
\end{scope}}
\draw[-{Latex[length=2mm]}] (-1.35,0)--(1.35,0) node[midway,above] {$\mu_a$};
\node at (0,-1.55) {$a\,t=1+w$};
\end{tikzpicture}
\end{adjustbox}
\caption{The $D_5$ digon flip replaces $r_0$ by $s_4$ and fixes $s_0$.}\label{fig:digon}
\end{figure}
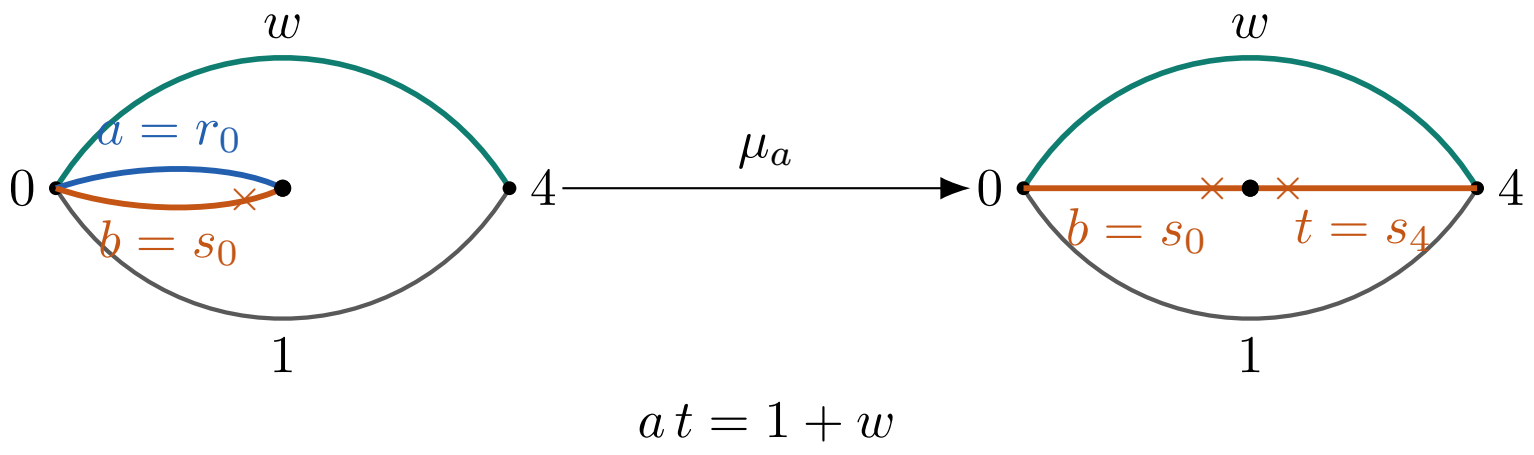

For the $D_5$ fan in Figure~\ref{fig:fan}, the exchange numerators are
\[
 (F_a,F_b,F_u,F_v,F_w)=(1+w,1+w,1+v,u+w,v+ab).
\]
The two fork flips keep different radii fixed. By \eqref{eq:radius} and the digon relation \cite[(8.1)]{FT},
\[
 \underbrace{r_0s_4}_{a a'}=r_0r_4Q
 =1+A_{0,4}=\underbrace{s_0r_4}_{b b'} .
\]
Figure~\ref{fig:digon} shows the first flip. The second is its image under $\epsilon$.

\begin{figure}[htbp]
\centering
\begin{adjustbox}{max width=\linewidth}
\begin{tikzpicture}[scale=1.05]
\coordinate (p) at (0,1.8);
\coordinate (im) at (-2,.8);\coordinate (ip) at (2,.8);
\coordinate (a) at (-2,-.8);\coordinate (b) at (0,-1.8);\coordinate (c) at (2,-.8);
\draw[boundary] (p)--(im)--(a)--(b)--(c)--(ip)--cycle;
\draw[plainarc] (im)--(p)--(ip);
\draw[peripheralarc] (im)--node[below=5pt] {$L_i=t s_i$}(ip);
\foreach \v in {p,im,ip,a,b,c} \fill (\v) circle (2pt);
\node[above] at (p) {$p$};\node[left] at (im) {$i^-$};\node[right] at (ip) {$i^+$};
\node[left] at (a) {$i+1$};\node[right] at (c) {$i-1$};\node[below] at (b) {$\cdots$};
\node[above left] at (-1,1.3) {$t$};\node[above right] at (1,1.3) {$t$};
\node[left] at (-2,0) {$1$};\node[right] at (2,0) {$1$};

\end{tikzpicture}
\end{adjustbox}
\caption{Cut along $r_i=t$, with $L_i=ts_i$ on the diagonal $i^-i^+$.}\label{fig:radiuscut}
\end{figure}
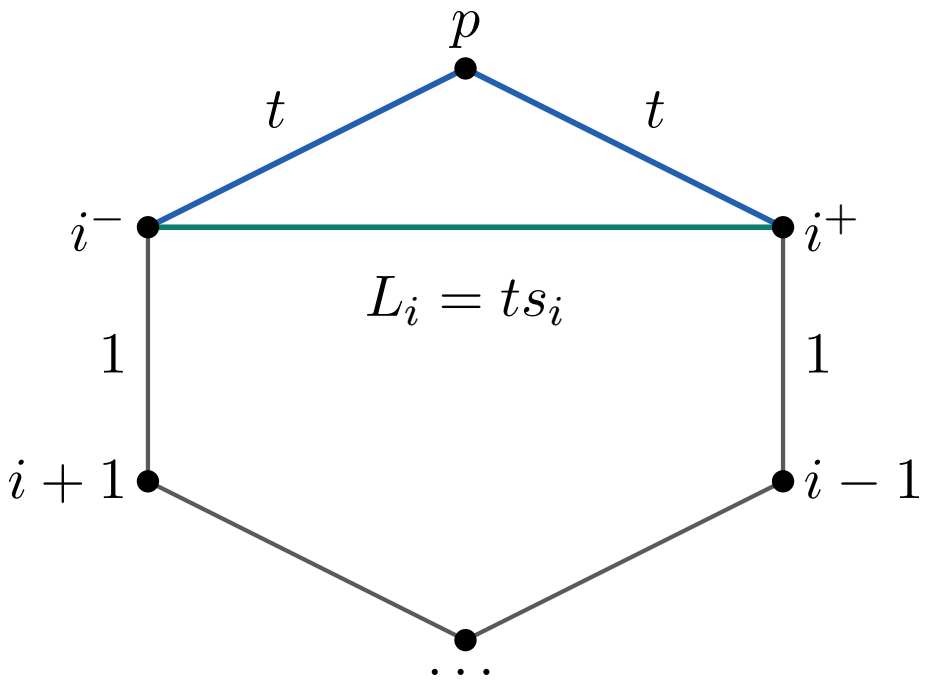

\FloatBarrier
Fix a plain radius $r_i=t$. Cutting along it gives the polygon $(p,i^-,i+1,\ldots,i-1,i^+)$, where $p$ is the puncture. The two cut sides have variable $t$, the other boundary sides have value $1$, and the diagonal $i^-i^+$ has variable $ts_i$ \cite[Lemma~8.2]{FT}. Put
\begin{equation}\label{eq:cutweights}
 \mu=(\alpha,0,\ldots,0,1-\alpha),\quad
 K_\tau=\begin{cases}\dl s_i\wedge\dl t&s_i\in\tau,\\0&s_i\notin\tau,\end{cases}
 \qquad \widehat S_{\alpha,e}=\iota^* S_\mu+K_\sigma-K_\tau ,
\end{equation}
where $\iota^*$ is the above substitution. Interchange the tags for a fixed notched radius. The rescaling $s_i\mapsto ts_i$ in Figure~\ref{fig:radiuscut} is unimodular. Its logarithmic Jacobian is constant. By Lemma~\ref{lem:composition} the two monomial changes on either side of the elementary lift contribute no trace term. The last two terms in \eqref{eq:cutweights} specify the chosen gauge on this link.

\begin{lemma}\label{lem:radiuscover}
The cut formula agrees on shared edges and satisfies every face relation except possibly the squares of punctured digons.
\end{lemma}
\begin{proof}
Every tagged triangulation contains at least two radii, so each edge retains one. With two fixed radii of the same tag, the intervals of a flip quadrilateral $Q$ have weights
\[
 (\lambda_j)=
 \begin{cases}
 (\alpha,0,0,1-\alpha)&Q=(p,A,B,C),\\
 \mathbf e_j&p\notin Q,\quad j\text{ the interval on the puncture side}.
 \end{cases}
\]
Both cuts give these same data. For a fixed conjugate pair the common side is $r_i s_i$, the corresponding interval has weight one and $K_\sigma-K_\tau=0$.

On a face retaining a radius, the preceding proposition and Lemma~\ref{lem:composition} give
\[
 \Omega_{\rm raw}^{D}+\sum_e\widehat S_{\alpha,e}
 =\iota^*\Big(\Omega_{\rm raw}^{A}+\sum_e S_{\mu,e}\Big)+\sum_e(K_\sigma-K_\tau)=0.
\]
Otherwise the $n-2$ fixed arcs are peripheral. If $k_*$ is the number of sides of the remaining punctured component and $k_C$ counts the sides of each ordinary component, then
\[
 2=k_*+\sum_C(k_C-3),\qquad k_*\ge2,\quad k_C\ge3
 \quad\Longrightarrow\quad k_*=2,\quad k_C=3.
\]
The remaining two flips form the punctured-digon square.
\end{proof}

\subsection{The digon correction}

\begin{figure}[htbp]\centering
\begin{adjustbox}{max width=\linewidth}
\begin{tikzpicture}[font=\small]
\node[facevertex] (a) at (-2.8,1.4) {$(r_i,r_j)=(x,y)$};
\node[facevertex] (b) at (2.8,1.4) {$(r_i,s_i)=(x,u)$};
\node[facevertex] (c) at (2.8,-1.4) {$(s_j,s_i)=(v,u)$};
\node[facevertex] (d) at (-2.8,-1.4) {$(s_j,r_j)=(v,y)$};
\draw[quiver] (a)--node[above] {fixed $r_i$}(b);
\draw[quiver] (b)--node[right] {fixed $s_i$}(c);
\draw[quiver] (c)--node[below] {fixed $s_j$}(d);
\draw[quiver] (d)--node[left] {fixed $r_j$}(a);
\node[align=center] at (0,0) {$yu=xv=a+b$\\[4pt]$\sum\widehat S_\alpha=8(X-D/2)\wedge(Y-D/2)$};
\end{tikzpicture}
\end{adjustbox}
\caption{Punctured-digon square and its residual two-form $\Psi_{ij}$.}\label{fig:digondefect}
\end{figure}
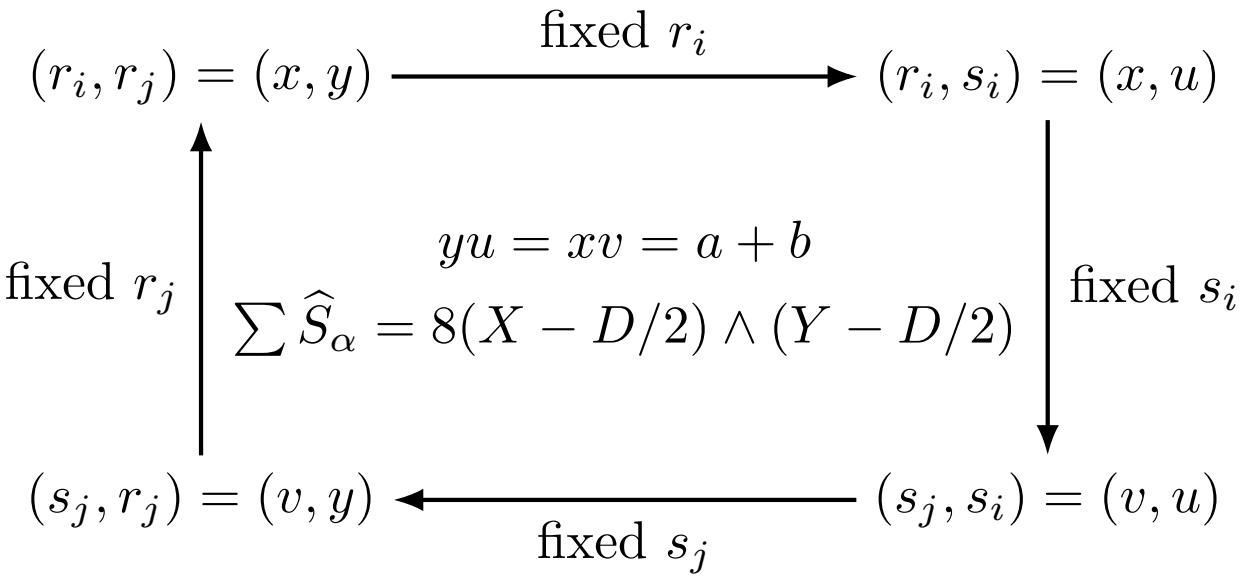

In this subsection $a,b$ denote the two fixed sides of a punctured digon, with value $1$ for an original boundary segment. Write
\[
 x=r_i,\quad y=r_j,\quad F=a+b,\quad
 u=s_i=F/y,\quad v=s_j=F/x,
\]
and orient its square as
\begin{equation}\label{eq:digonpath}
 (x,y)\longrightarrow(x,u)\longrightarrow(v,u)
       \longrightarrow(v,y)\longrightarrow(x,y).
\end{equation}
Set $X=\dl x$, $Y=\dl y$, $A=\dl a$, $B=\dl b$, and $D=\dl F$. Figure~\ref{fig:digondefect} records the orientation and the sum before tag compensation.

Write $\varepsilon_\tau=-1,0,1$ for a triangulation with only plain radii, a conjugate pair, or only notched radii, respectively. Define
\begin{equation}\label{eq:tagterm}
 C_e=\begin{cases}
 2(\varepsilon_\sigma-\varepsilon_\tau)\,\dl r_i\wedge\dl s_i&
 \text{state change at }i,\\
 0&\text{otherwise},
 \end{cases}
 \qquad S^{\rm tag}_{\alpha,e}=\widehat S_{\alpha,e}+C_e .
\end{equation}

\begin{proposition}\label{prop:taglift}
On \eqref{eq:digonpath} the cut forms have sum
$\Psi_{ij}=8(X-D/2)\wedge(Y-D/2)$. The tagged forms satisfy every face relation and are independent of $\alpha$ up to gauges. At $\alpha=1/2$ they are equivariant for dihedral symmetries and global tag inversion.
\end{proposition}
\begin{proof}
On a fixed radius link $C_e=H_\sigma-H_\tau$ with $H_\tau=0$ off the conjugate seeds and $H_\tau=\pm2\,\dl r_i\wedge\dl s_i$ there, with plus for a fixed plain radius. This preserves every covered relation.

First compare the cut parameters. In \eqref{eq:vertexpotential} set $v_p=\beta-\alpha$, $v_a=0$ for $a\ne p$. For a one-tag seed let $R_j$ be the logarithmic differentials of its radii in cyclic order and $b_j$ the side opposite $p$ between them. Then
\begin{equation}\label{eq:cutcoboundary}
 \widehat S_{\alpha,e}-\widehat S_{\beta,e}
 =(\alpha-\beta)(\Theta_\sigma-\Theta_\tau),\qquad
 \Theta_\tau=-2\sum_j(R_j-R_{j+1})\wedge\dl b_j .
\end{equation}
Only triangles incident to $p$ contribute. At a conjugate seed the difference of the two cut-side forms is $\dl t-\dl t=0$, so $\Theta_\tau=0$ there. Thus all loop sums are independent of $\alpha$.

Take $\alpha=1/2$. For the edge entering a conjugate seed with fixed radius form $T$, the cut sides are $(T,A,B,T)$ and the new diagonal form is $N+T$. Substitution in \eqref{eq:mainform} gives
\begin{align}
 \mathcal E(O,N,T)&=-O\wedge(N+T)-(N+T-O)\wedge(A+B)+N\wedge T\notag\\
 &=-O\wedge N+(N-O)\wedge(T-A-B)-T\wedge(A+B).\label{eq:taggededge}
\end{align}
Put $U=D-Y$, $V=D-X$. The elementary lifts commute since $F$ uses only the sides. With the signs from \eqref{eq:digonpath},
\begin{align*}
 \sum_e\widehat S_{1/2,e}
 &=\mathcal E(Y,U,X)-\mathcal E(V,X,U)+\mathcal E(U,Y,V)-\mathcal E(X,V,Y)\\
 &=2(X\wedge Y+V\wedge U-X\wedge U+Y\wedge V)\\
 &=8X\wedge Y+4(Y-X)\wedge D,\\
 \sum_e C_e&=4X\wedge U-4Y\wedge V=-8X\wedge Y+4(X-Y)\wedge D .
\end{align*}
The first sum has $X\wedge Y$ coefficient $8$ and is nonzero. The total sum is zero. Thus the tag term cancels a defect that a global difference of seed forms could not change. Reversal negates both corrections. At equal cut weights reflection changes the signs of both $\delta$ and the cyclic wedge sum in \eqref{eq:mainform}. Tag inversion changes both signs in $(\varepsilon_\sigma-\varepsilon_\tau,\dl r_i\wedge\dl s_i)$. Rotations relabel the formula.
\end{proof}

For a puncture with two radii the two triangles give
\[
 \Theta_{(r_i,r_j)}=-2(X-Y)\wedge(A-B),\qquad
 \Theta_{(r_i,s_i)}=\Theta_{(r_j,s_j)}=0.
\]
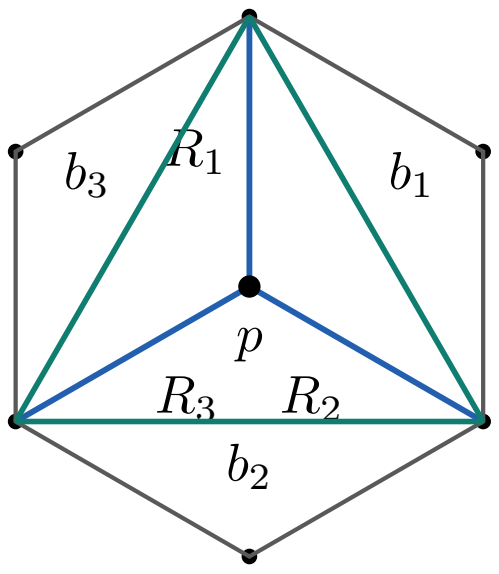
Figure~\ref{fig:cutgauge40} displays the same local rule for three radii.

\begin{figure}[htbp]\centering
\begin{adjustbox}{max width=\linewidth}
\begin{tikzpicture}[scale=1.05,font=\small]
\coordinate (p) at (0,0);
\foreach \i in {0,...,5}{\coordinate (v\i) at ({90-60*\i}:1.7);\fill (v\i) circle(1.4pt);}
\draw[boundary] (v0)--(v1)--(v2)--(v3)--(v4)--(v5)--cycle;
\draw[plainarc] (p)--node[left] {$R_1$}(v0);
\draw[plainarc] (p)--node[below left] {$R_2$}(v2);
\draw[plainarc] (p)--node[below right] {$R_3$}(v4);
\draw[peripheralarc] (v0)--node[above right] {$b_1$}(v2);
\draw[peripheralarc] (v2)--node[below] {$b_2$}(v4);
\draw[peripheralarc] (v4)--node[above left] {$b_3$}(v0);
\fill (p) circle(2pt);\node[below=4pt] at (p) {$p$};
\node[align=flush left,text width=6.5cm] at (5.6,0) {Each puncture triangle contributes\\[4pt]$-2(R_a-R_{a+1})\wedge\dl b_a$.\\[8pt]At a conjugate seed the two cut sides agree, so the contribution is zero.};
\end{tikzpicture}
\end{adjustbox}
\caption{Puncture triangles contributing to the gauge $\Theta_\tau$.}\label{fig:cutgauge40}
\end{figure}
\FloatBarrier

\subsection{Regularity on full overlaps}\label{sec:avoid}

A height-one prime of $S_{\tau\sigma}$ contracts to a height-one prime $\mathfrak p$ of $\A$ by localization. Write $E(\mathfrak p)$ for the set of cluster variables in $\mathfrak p$. We verify the connectivity condition of Lemma~\ref{lem:divisorialcriterion}(i) after deleting all clusters meeting $E(\mathfrak p)$.

\begin{lemma}\label{lem:facet}
If $F$ is a facet of a polytope $P$, the graph on $\operatorname{Vert}(P)\setminus F$ is connected.
\end{lemma}
\begin{proof}
Choose a generic linear functional $\ell$ with
$\max_{v\notin F}\ell(v)<\min_{w\in F}\ell(w)$ and minimizer $v_0$. The tangent cone at $v\ne v_0$ gives
\[
 v_0-v=\sum_{w\sim v}\lambda_w(w-v),\qquad
 0>\ell(v_0)-\ell(v)=\sum_{w\sim v}\lambda_w(\ell(w)-\ell(v)),
 \qquad \lambda_w\ge0.
\]
Thus some adjacent $w$ has smaller $\ell$. Iterating from $v\notin F$ reaches $v_0$ entirely off $F$.
\end{proof}

\paragraph{Polygons.}
For $A_n$, $n\ne3$, the cluster variables are nonassociate prime elements \cite[Corollary~5.16]{GELS}, \cite[Corollary~2.3]{GLS}. Thus $|E|\le1$ and Lemma~\ref{lem:facet} applies.

For $A_3$, rotate the hexagon so a chosen member of $E$ is in the fan $(x,y,z)=(X_{15},X_{25},X_{35})$. Set $x'=X_{02}$, $y'=X_{13}$, $z'=X_{24}$. Ptolemy gives
\[
\begin{aligned}
 xx'&=zz'=1+y,\qquad yy'=x+z,&
 X_{04}&=\frac{x'+z'}y=\frac{(1+y)y'}{xz},\\
 X_{03}&=\frac{1+x'z}{y}=\frac{y'+z}{x},&
 X_{14}&=\frac{1+z'x}{y}=\frac{y'+x}{z}.
\end{aligned}
\]
Using the generic points of the strata of Theorem~\ref{thm:global} gives, up to reflection,
\[
\begin{array}{c|c|l}
 I&\text{free coordinates}&E\\\hline
 \{x\}&x',z&\{15,24\}\\
 \{y\}&x,y'&\{25\}\\
 \{x,z\}&x',z'&\{15,35,13\}.
\end{array}
\]
In each case some vertex $v$ is incident to no forbidden diagonal. Flipping a frontier diagonal of the triangles at $v$ increases the number of diagonals at $v$ by one, so every allowed triangulation connects to its fan.

\paragraph{Punctured polygons of rank at least five.}

Let $R^+=\{r_j\}_j$, $R^-=\{s_j\}_j$.
\begin{lemma}\label{lem:divisors}
For $n\ge5$, the nonempty supports are
\[
 \{A_{i,\ell}\},\quad\{r_i,s_i\},\quad R^+,\quad R^-.
\]
Every peripheral variable is prime. With $E(P_\pm)=R^\pm$ and $E(P_i)=\{r_i,s_i\}$,
\[
 \operatorname{div}(r_i)=P_++P_i,qquad
 \operatorname{div}(s_i)=P_-+P_i.
\]
\end{lemma}
\begin{proof}
In the tagged fan at $i$, put $p_\ell=A_{i,\ell}$. Its exchange polynomials are
\[
\begin{array}{c|cccc}
u&r_i,s_i&p_2&p_\ell\ (3\le\ell\le n-2)&p_{n-1}\\\hline
F_u&1+p_{n-1}&1+p_3&p_{\ell-1}+p_{\ell+1}&p_{n-2}+r_i s_i .
\end{array}
\]
They are irreducible, with sole nonsingleton partner set $\{r_i,s_i\}$. The acyclic divisor formula \cite[Lemma~4.5 and Theorem~4.9]{GELS} gives one prime divisor of each $p_\ell$ and two of each radius, all with multiplicity one. Varying $i$ gives primeness of every peripheral variable. Distinct cluster variables are nonassociate atoms \cite[Corollary~2.3]{GLS}. Hence
\[
 (A_{j,\ell})\subseteq\mathfrak p,\quad \operatorname{ht}\mathfrak p=1
 \quad\Longrightarrow\quad
 \mathfrak p=(A_{j,\ell}),\qquad E(\mathfrak p)=\{A_{j,\ell}\}.
\]
In the all-plain chart, $Q=\sum_j t_jt_{j+1}$ with $t_j=r_j^{-1}$. The submatrix on four consecutive indices has rank $4$ (its double is the adjacency matrix of $P_4$). Thus
\[
 \operatorname{rank}Q\ge4>2\quad\Longrightarrow\quad
 Q\text{ is irreducible}.
\]
It has no monomial factor. The contraction of $(Q)$ is $P_-$, since
\[
 \nu_{(Q)}(r_j)=0,\qquad s_j=r_jQ\ \Longrightarrow\ \nu_{(Q)}(s_j)=1 .
\]
Tag inversion gives $P_+$. For the remaining prime, use the chart obtained by mutating $r_i$, with $H_i=r_{i-1}+r_{i+1}$ and $u_i=H_i/r_i$. There
\[
 Q=\frac{u_i}{r_{i-1}r_{i+1}}+
 \sum_{j\notin\{i-1,i\}}\frac1{r_jr_{j+1}},
\]
\[
 Q\bmod H_i=-r_{i-1}^{-2}u_i+\text{a term independent of }u_i .
\]
Consequently $\nu_{(H_i)}(Q)=0$ and
\[
 \nu_{(H_i)}(r_j)=\nu_{(H_i)}(s_j)=\delta_{ij}.
\]
Contracting $(H_i)$ gives $P_i$. These primes exhaust the two divisors of each radius.
\end{proof}

\begin{lemma}\label{lem:avoid}
For each $E=E(\mathfrak p)$ in Lemma~\ref{lem:divisors}, the exchange graph on $\{\tau:\tau\cap E=\varnothing\}$ is nonempty and connected.
\end{lemma}
\begin{proof}
For $E=\{A_{i,\ell}\}$ delete the corresponding facet of the generalized associahedron \cite{CFZ} and apply Lemma~\ref{lem:facet}. For $E=R^\pm$, a permitted triangulation has at least two radii of the opposite tag. Flips to the puncture fans in the cut sectors give
\[
 \tau\cap R^\pm=\varnothing\quad\Longrightarrow\quad
 \tau\xrightarrow{\text{sector flips}}R^\mp .
\]
For $E=\{r_i,s_i\}$, the same sector argument connects every same-tag triangulation to
$T_i^\pm=(R^\pm\setminus E)\cup\{A_{i-1,2}\}$. In the sector containing $i$, use Lemma~\ref{lem:facet} on its polygon to keep the diagonal to $i$ absent. For a conjugate pair at $j\ne i$, fix $\{r_j,s_j\}$ and flip in the complementary polygon until the triangle adjacent to the loop has third vertex $k\notin\{i,j\}$. If $S$ denotes the remaining peripheral arcs, the two tag-changing flips give
\[
 T_i^+\ \longleftrightarrow^*\ S\cup\{r_j,r_k\}
 \ \longleftrightarrow\ S\cup\{r_j,s_j\}
 \ \longleftrightarrow\ S\cup\{s_j,s_k\}
 \ \longleftrightarrow^*\ T_i^- .
\]
All these seeds avoid $E$, and the peripheral flips connect the original conjugate seed to the displayed one. For $E=\varnothing$ the exchange graph itself is connected.
\end{proof}

\begin{lemma}\label{lem:d4avoid}
In type $D_4$ the clusters avoiding $E(\mathfrak p)$ form a connected graph.
\end{lemma}
\begin{proof}
Index four centres $C_i$ and four triples $L_i=(L_{ia})_{a=1}^3$ by $i\in\mathbb Z/4$. Starting at the star with centre $C_0=X$ and leaves $L_0=(A,B,C)$ all pointing inward, alternate mutation of the centre and of all leaves. Then
\[
 C_iC_{i+1}=1+\prod_a L_{ia},\qquad L_{i-1,a}L_{ia}=1+C_i.
\]
For $P=ABC$, $t=1+X$ these relations close after four steps, as seen from the entrywise formulas
\[
\begin{array}{c|cc}
 i&C_i&L_i\\ \hline
 1&(P+1)/X&(P+t)/(X L_0)\\
 2&(P^2+(3X+2)P+t^3)/(PX^2)&(P+t^2)L_0/(PX)\\
 3&(P+t^3)/(PX)&t/L_0 .
\end{array}
\]
The $16$ entries are distinct and exhaust the variables. For $\{a,b,c\}=\{1,2,3\}$, the clusters are
\[
\begin{array}{c|l|r}
 &\text{variables}&\text{number}\\\hline
 \mathcal B_i & C_i\text{ and one of }L_{i-1,j},L_{ij}\text{ for each }j &4\cdot8\\
 M_{ia}&L_{i-1,a},L_{i+1,a},L_{ib},L_{ic}&4\cdot3\\
 Q_{ab}&L_{0a},L_{2a},L_{1b},L_{3b}\quad(a\ne b)&3\cdot2
\end{array}
\]
Indeed $\mathcal B_i$ is a cube of commuting leaf mutations. Flipping its centre in a mixed choice and then one of the two leaves with index $i$ gives the next two rows by
\[
 C_iL_{i+1,a}=L_{i-1,a}+L_{ib}L_{ic},\qquad
 L_{ic}L_{i+2,b}=L_{i-1,a}+L_{i+1,a}.
\]
The $32+12+6=50$ distinct clusters exhaust type $D_4$ by the cluster count in \cite{FZII,FZass}.

For $E\ne\varnothing$, cyclically shift so $X$ or a member of $L_0$ vanishes. On $X=0$ put $P=XC_1-1$ before specialization. Then
\[
 \begin{aligned}
 C_2&=\frac{C_1^2+3C_1+3+X}{P},& C_3&=\frac{C_1+3+3X+X^2}{P},\\
 L_1&=\frac{C_1+1}{L_0},& L_2&=\frac{(C_1+2+X)L_0}{P}.
 \end{aligned}
\]
Thus $E=\{X\}$ generically and Lemma~\ref{lem:facet} applies. Otherwise let $I$ be the nonempty set of vanishing leaf indices and $k=|I|$. Write $L_{0a}=t/L_{3a}$ for $a\in I$. At the generic point $P=t^kR$ with $R$ a nonconstant Laurent monomial in the free coordinates. Thus, identifying $L_i$ with its set of entries,
\[
 \operatorname{ord}_t(P+t^j)=\min(k,j),\qquad
 E=\begin{cases}
 L_0 & k=3,\\
 \{L_{ia}:i\text{ even},\,a\in I\}\cup
 \{L_{ia}:i\text{ odd},\,a\notin I\}&k=1,2 .
 \end{cases}
\]
For $E=L_0$, cubes $\mathcal B_2,\mathcal B_3$ survive and meet by the centre flip fixing $L_2$. The single surviving vertices of $\mathcal B_0,\mathcal B_1$ attach by the flips fixing $L_3,L_1$. The only other vertices are $M_{2a}$, adjacent to both full cubes.

For $k=1,2$, shift once if necessary so that the allowed indices are $b,c$ at even levels and $a$ at odd levels. Each cube contributes one vertex. Those of $\mathcal B_i,\mathcal B_{i+1}$ attach to $M_{ia}$ for $i=0,2$. The remaining two vertices give the paths
\[
 M_{0a}\longleftrightarrow Q_{ba}\longleftrightarrow M_{2a},
 \qquad M_{0a}\longleftrightarrow Q_{ca}\longleftrightarrow M_{2a}.
\]
Each indicated pair shares three variables. This proves connectivity in all cases.
\end{proof}

\subsection{Comparison with the acyclic fan}\label{sec:surfcomp}
The face identities and Section~\ref{sec:avoid} give regular surface lifts on all intersections by Lemma~\ref{lem:divisorialcriterion}(i). Their central charge and weight-zero algebra are $2n$ and $\A$, as in Theorem~\ref{thm:global}. Denote them by $\mathcal D^{\rm pol}_\mu$ in type $A$ and $\mathcal D^{\rm tag}_\alpha$ in type $D$. We compare these sheaves with $\mathcal D_s$ over the identity of $U$.

Write $G_\tau(b)$ for the momentum shift by $b$ on $T_\tau$. In common rational coordinates let $\delta_{\tau\sigma}$ be the surface correction minus the matrix correction. By Lemma~\ref{lem:local},
\[
 \Phi^{\rm surf}_{\tau\sigma}=G_\tau(\delta_{\tau\sigma})\Phi^{\rm mat}_{\tau\sigma},
 \qquad
 \Phi^{\rm mat}_{\tau\sigma}G_\sigma(b)=G_\tau(b)\Phi^{\rm mat}_{\tau\sigma}.
\]
In particular $\delta_{\tau\sigma}+\delta_{\sigma\rho}=\delta_{\tau\rho}$.
The equation $G_\tau(b_\tau)\Phi^{\rm surf}_{\tau\sigma}
=\Phi^{\rm mat}_{\tau\sigma}G_\sigma(b_\sigma)$ becomes
\begin{equation}\label{eq:criterion}
 \mathcal D^{\rm surf}\simeq_g\mathcal D_s
 \quad\Longleftrightarrow\quad
 \delta_{\tau\sigma}=b_\sigma-b_\tau\quad\text{on every overlap},
 \qquad b_\tau\in\Omega^2_{\rm cl}(T_\tau).
\end{equation}
Corollary~\ref{cor:matrixgauge} allows us to use the simultaneous choices of Proposition~\ref{prop:cube} throughout.

\begin{theorem}\label{thm:surface}
Let $s$ be the indicated acyclic fan, with boundary segments specialized to $1$. The surface flips define conformal CDOs on $U$ and satisfy
\[
\begin{array}{rll}
 A_n\ (n\ge2)&s=(x_{0,2},\ldots,x_{0,n+1}),&
 \mathcal D^{\mathrm{pol}}_\mu\simeq_g\mathcal D_s,\\[2pt]
 D_n\ (n\ge4)&s=(r_0,s_0,A_{0,2},\ldots,A_{0,n-1}),&
 \mathcal D^{\mathrm{tag}}_\alpha\not\simeq_g\mathcal D_s .
\end{array}
\]
Here $\mu$ is any system of boundary weights of sum one and $\alpha\in\C$ is any cut parameter. All values of $\alpha$ give gauge-equivalent tagged sheaves.
\end{theorem}
\begin{proof}
\emph{The polygon fan.}
Put $x_i=x_{0,i+1}$ for $1\le i\le n$, $x_0=x_{n+1}=1$ and
\[
 x_i y_i=x_{i-1}+x_{i+1},\qquad q_i=\dl x_i,\qquad q'_i=\dl y_i .
\]
By Proposition~\ref{prop:polygon} we may put all weight on the boundary edge $01$. For the flip at $i$ take $(0,i,i+1,i+2)$ in cyclic order. With $L=q_{i-1}$ and $R=q_{i+1}$,
\begin{align*}
 (e_j)&=(L,0,0,R),& (\lambda_j)&=(1,0,0,0),\\
 q_i+q'_i&=\frac{x_{i-1}L+x_{i+1}R}{x_{i-1}+x_{i+1}},&
 (q_i+q'_i)\wedge(L-R)&=R\wedge L .
\end{align*}
This includes the end flips, since $q_0=q_{n+1}=0$. Subtracting \eqref{eq:cube} from \eqref{eq:mainform} gives
\[
 \delta_{\varnothing,\{i\}}
 =\tfrac12(q'_i-q_i)\wedge(L-R)+\tfrac12R\wedge L
 =q'_i\wedge(L-R).
\]
For independent $I$ the other flips leave each of these quadrilaterals unchanged. The elementary maps commute and their composite has no trace correction, since only the columns in $I$ vary and $D_i V_I=0$ for $i\in I$. Hence
\[
 b_\varnothing=0,\qquad
 b_I=\delta_{\varnothing I}=\sum_{i\in I}q'_i\wedge(q_{i-1}-q_{i+1})
 \in\Omega^2_{\rm cl}(T_I).
\]
Indeed $y_i$ and the two neighbouring $x$'s are units there. Now
$\delta_{IJ}=\delta_{\varnothing J}-\delta_{\varnothing I}=b_J-b_I$
as rational forms, hence on $T_I\cap T_J$. The tori of Theorem~\ref{thm:global} miss only codimension at least two. Lemma~\ref{lem:divisorialcriterion}(ii) extends these gauges to $U$.

\medskip
\noindent\emph{The tagged fan.}
We work on the fan torus $T_0$ and its two neighbours $T_a,T_b$ at the fork. With $\mathbf u=(A_{0,2},\ldots,A_{0,n-2})$ and $w=A_{0,n-1}$, \eqref{eq:radius} gives
\[
 a=r_0,\quad b=s_0,\quad a'=s_{n-1},\quad b'=r_{n-1},\qquad
 aa'=bb'=r_0r_{n-1}Q=1+w .
\]
The peripheral vertices form a path ending at $w$, with the two arrows at the fork both pointing towards the leaves up to simultaneous reversal (Figure~\ref{fig:fan}). This is acyclic also for $n=4$. Set
\[
 P=\dl a,\quad R=\dl b,\quad Z=\dl w,\quad H=\dl(1+w),\quad
 P'=H-P,\quad R'=H-R .
\]

\smallskip
\noindent\emph{Signs of the two outgoing flips.}
By \eqref{eq:cutcoboundary} take $\alpha=1/2$. For each flip write $O,N,T$ for the old, new and fixed radius forms. The cut starts with the loop of form $O+T$ and ends with the diagonal of form $N$. In Figure~\ref{fig:digon} the first flip goes from a conjugate pair to two notched radii. The other flip gives two plain radii. Thus
\[
\begin{array}{c|c|ccc|c|c|c}
 \text{flip}&\text{fixed}&O&N&T&
 \varepsilon_{\rm target}-\varepsilon_0& K_{\rm target}-K_0 & C_e\\\hline
 a\to a' & b & P & P' & R & +1 & -P\wedge R & 2P\wedge R\\
 b\to b' & a & R & R' & P & -1 & -R\wedge P & 2R\wedge P
\end{array}
\]
In the ordered variables $(O,T)$ the tag term is $2O\wedge T$ in both rows. For the outgoing orientation the sides and weights are
\[
 (e_j)=(A,B,T,T),\qquad
 \{A,B\}=\{0,Z\},\qquad (\lambda_j)=(0,0,\tfrac12,\tfrac12).
\]
Thus $(c_j)=(-2,-2,0,0)$ and the alternating weight is zero. Equations~\eqref{eq:mainform}, \eqref{eq:cutweights} and \eqref{eq:tagterm} give directly
\begin{align*}
 S^{\rm tag}
 &=-(O+T)\wedge N-(N-O-T)\wedge Z-O\wedge T+2O\wedge T\\
 &=-O\wedge N+H\wedge T+(T-2N)\wedge Z ,
\end{align*}
since $O+N=H$ and $H\wedge Z=0$. Reversing the incoming flip gives the same expression, $-\mathcal E(N,O,T)+2O\wedge T$, by \eqref{eq:taggededge}. The matrix contribution is $-O\wedge N$ by \eqref{eq:cube}. In the respective target coordinates we obtain
\begin{equation}\label{eq:fork}
 \begin{aligned}
 \delta_a=\delta_{0a}&=H\wedge R+(R-2P')\wedge Z,\\
 \delta_b=\delta_{0b}&=H\wedge P+(P-2R')\wedge Z.
 \end{aligned}
\end{equation}

\smallskip
\noindent\emph{A residue test on the three tori.}
Put $t=1+w$. The divisor $t=0$ lies outside the common overlap. We test regularity of a prospective target gauge along this divisor separately in $T_a$ and $T_b$. In each row take $\partial_t$ with the indicated two radius coordinates and $\mathbf u$ fixed. For a regular two-form $\xi$ on the respective overlap define
\begin{align*}
 \rho_a(\xi)&=[t^{-1}]\operatorname{CT}_{a',b}
                 \xi(\partial_t,b\partial_b),\\
 \rho_b(\xi)&=[t^{-1}]\operatorname{CT}_{a,b'}
                 \xi(\partial_t,a\partial_a).
\end{align*}
Indeed, the first overlap has ring $\C[\mathbf u^{\pm1},w^{\pm1},t^{-1},(a')^{\pm1},b^{\pm1}]$, and the second has the same description with $(a',b)$ replaced by $(a,b')$. The symbol $\operatorname{CT}$ extracts the coefficient of bidegree $(0,0)$ and $[t^{-1}]$ takes the Laurent coefficient at $t=0$. Since $Z=dt/(t-1)$, regular forms on $T_a$ and $T_b$ have zero respective residues. By \eqref{eq:fork},
\begin{equation}\label{eq:forktest}
 \rho_a(\delta_a)=\rho_b(\delta_b)
 =[t^{-1}]\left(\frac1t-\frac1{t-1}\right)=1 .
\end{equation}

One can also check the parameter directly. For the outgoing weights $(0,0,1-\alpha,\alpha)$, \eqref{eq:mainform} gives
\[
 S^{\rm tag}_\alpha-S^{\rm tag}_{1/2}
 =(\alpha-\tfrac12)(N-O-2T)\wedge(A-B)
 =(2\alpha-1)(N-T)\wedge(A-B).
\]
Here $A-B=\pm Z$, so this difference is regular in the target chart.

Now let $\gamma$ be any regular two-form on $T_0$. Expand its coefficients in the logarithmic basis. Under the two substitutions,
\[
 \begin{array}{c|c|c}
 & a^k b^\ell &\text{basis change}\\\hline
 T_a &t^k(a')^{-k} b^\ell & P=dt/t-P'\\
 T_b &t^\ell a^k(b')^{-\ell}& R=dt/t-R' .
 \end{array}
\]
The basis changes have radius degree zero. Thus only $(k,\ell)=(0,0)$ can contribute, even if $k$ or $\ell$ is negative. Write
\[
 \operatorname{CT}_{a,b}\gamma=
 c\,P\wedge R+P\wedge\lambda+R\wedge\mu+\nu,
 \qquad c\in\C[w^{\pm1},\mathbf u^{\pm1}],
\]
where $\lambda,\mu,\nu$ are regular forms in the peripheral variables alone. For example, on $T_a$ the factor $P$ acquires $dt/t$, but $\lambda(b\partial_b)=0$. The possible pole of $R\wedge\mu$ on $T_b$ likewise disappears since $\mu(a\partial_a)=0$. The first term gives
\[
 (dt/t-P')\wedge R,\qquad P\wedge(dt/t-R')
 \quad\Longrightarrow\quad
 \rho_a(\gamma)=c(-1,\mathbf u),\qquad
 \rho_b(\gamma)=-c(-1,\mathbf u).
\]
If \eqref{eq:criterion} held, then $b_a=b_0+\delta_a$ and $b_b=b_0+\delta_b$. Consequently
\[
 0=\rho_a(b_a)+\rho_b(b_b)
   =\underbrace{\rho_a(b_0)+\rho_b(b_0)}_{0}
    +\underbrace{\rho_a(\delta_a)+\rho_b(\delta_b)}_{2} .
\]
Equivalently, $c(-1,\mathbf u)$ would be both $-1$ and $1$. This contradiction already excludes arbitrary regular two-forms on these three tori, hence also closed ones.
\end{proof}

Proposition~\ref{prop:taglift} cancels the square defect within the tagged system. The sum $\rho_a(\delta_a)+\rho_b(\delta_b)=2$ compares the tagged and matrix systems. It is unchanged by regular seed gauges on either system.

\section{Global sections as abstract vertex algebras}\label{sec:abstract}

Gauge equivalence fixes functions and uses closed two-forms. An abstract vertex algebra isomorphism need preserve neither the function subalgebra nor the grading. We show that its existence would force the difference in \eqref{eq:fork} to be a difference of \emph{regular} two-forms. The residue test in Section~\ref{sec:surfcomp} excludes even this weaker condition.

\subsection{Projection to weights zero and one}

\begin{lemma}\label{lem:polyrigid}
Let $\A$ be as in Theorem~\ref{thm:global}. If a $\C$-algebra map $\psi:\A\to\A[t]$ satisfies $\psi|_{t=1}=\mathrm{id}$, then $\psi(f)=f$ for every $f\in\A$.
\end{lemma}
\begin{proof}
Put $K=\operatorname{Frac}\A$, $u_i=\psi(x_i)\in K[t]\setminus\{0\}$ for the acyclic seed, and take absolute differentials over $\C$. Consider
\[
 \Xi=\bigwedge_{i=1}^n\dl u_i
 =\Xi_0(t)+dt\wedge\Xi_1(t),\qquad
 \Xi_j(t)\in\Omega^{n-j}_{K/\C}\otimes_K K(t).
\]
At a monic irreducible $q\in K[t]$ write $u_i=q^{m_i}v_i$ with $v_i$ a unit in $K[t]_{(q)}$. Set $I=\{i:m_i>0\}$. Reduction modulo $q$ gives a point of $X$ over $\kappa=K[t]/(q)$. As in the proof of Theorem~\ref{thm:global}, $I$ is independent and, for $i\in I$,
\[
 \prod_{j\notin I}\bar v_j^{B_{ji}}=-1,\qquad
 \sum_{j\notin I} B_{ji}\,\dl\bar v_j=0\quad\text{in }\Omega^1_{\kappa/\C}.
\]
For each $i\in I$ at least one $B_{ji}$ with $j\notin I$ is nonzero, since $1\ne-1$. All the corresponding factors occur in $\bigwedge_{j\ne i}\dl\bar v_j$. Hence
\[
 \Xi=\bigwedge_i\dl v_i+\frac{dq}{q}\wedge\eta,\qquad
 \eta=\sum_{i\in I}(-1)^{i-1}m_i\bigwedge_{j\ne i}\dl v_j,\qquad
 \bar\eta=0\quad\text{in }\Omega^{n-1}_{\kappa/\C}.
\]
By the presentation $\kappa=K[t]_{(q)}/(q)$, reduction of forms has kernel the differential ideal $(q,dq)$. Thus
\[
 \eta=q\eta_0+dq\wedge\eta_1\quad\Longrightarrow\quad
 \frac{dq}{q}\wedge\eta=dq\wedge\eta_0 .
\]
Here the second summand of $\eta$ is omitted in degree zero. This proves regularity at all finite primes, so $\Xi_1(t)$ is polynomial.

At infinity put $z=1/t$. Each $\dl u_i$ is a regular form plus an integral multiple of $dz/z$. Thus $\Xi$ has at most a simple pole, whereas $dt=-dz/z^2$. The coefficient $\Xi_1(1/z)$ must therefore vanish at $z=0$, giving $\Xi_1=0$. Write $d_K$ for differentiation with $t$ fixed. Since $u_i(1)=x_i$, the $d_K\log u_i$ are independent over $K(t)$. Consequently
\[
 0=\iota_{\partial_t}\Xi
 =\sum_i(-1)^{i-1}\frac{\partial_tu_i}{u_i}
       \bigwedge_{j\ne i}d_K\log u_j
 \quad\Longrightarrow\quad u_i=x_i .
\]
The exchange equations now give $\psi(y_i)=y_i$, and \eqref{eq:ci} finishes the proof.
\end{proof}

For a graded algebra of global fields write $\pi_i$ for projection to weight $i$. For $u,v$ of weight one and $f$ of weight zero put
\[
 u*f=u_{(-1)}f,\qquad \rho(u)f=u_{(0)}f,\qquad
 \langle u,v\rangle=u_{(1)}v .
\]
These are among the operations of the weight-zero and weight-one truncation \cite{GMS}.

\begin{lemma}\label{lem:project}
Let $V,V'$ be two of the global vertex algebras on $U$ and let $F:V\to V'$ be a vertex algebra isomorphism. Then $\varphi=\pi'_0F|_{V_0}$ is an algebra isomorphism. There is a linear map $J_F:V_1\to V'_1$ satisfying
\begin{equation}\label{eq:lowdata}
 \begin{aligned}
 J_F(Tf)&=T\varphi(f),&
 J_F(u*f)&=J_F(u)*\varphi(f),\\
 \rho(J_F(u))\varphi(f)&=\varphi(\rho(u)f),&
 \langle J_F(u),J_F(v)\rangle&=\varphi(\langle u,v\rangle).
 \end{aligned}
\end{equation}
\end{lemma}
\begin{proof}
Write $G=F^{-1}$ and let $S'_t$ multiply $V'_r$ by $t^r$. For arbitrary states $a,b$ one has
\[
 S'_t(a_{(-1)}b)=(S'_ta)_{(-1)}(S'_tb),\qquad
 \pi_0(a_{(-1)}b)=(\pi_0a)(\pi_0b)
\]
in the respective algebras, since weights add and are nonnegative. Hence
\[
 \psi_t=\pi_0\,G\,S'_t\,F|_{V_0}:\A\to\A[t]
\]
is a unital algebra map, with $G$ applied coefficientwise. Each state has finite weight support by the finite subcover in Theorem~\ref{thm:global}. No compatibility of $S'_t$ with other products is needed. Since $\psi_1=\mathrm{id}$, Lemma~\ref{lem:polyrigid} gives
\[
 (\pi_0 G|_{V'_0})\,\varphi=\psi_0=\psi_1=\mathrm{id}.
\]
Interchanging $F$ and $G$ gives the other inverse. This identifies the projected map $\varphi$ without assuming $F(V_0)\subseteq V'_0$.

For $u\in V_1$ set
\[
 k(u)=\varphi^{-1}\pi'_0 F(u),\qquad
 \widehat u=u-k(u),\qquad J_F(u)=\pi'_1 F(\widehat u).
\]
Then $\pi'_0 F(\widehat u)=0$. Since $F$ commutes with translation and preserves the $(-1)$-product,
\[
 k(Tf)=0,\quad
 \varphi(k(u*f))=(\pi'_0F(u))\varphi(f),\quad
 \widehat{u*f}=\widehat u*f .
\]
Thus $\pi'_1TF(f)=T\varphi(f)$ and
$\pi'_1(F(\widehat u)_{(-1)}F(f))=J_F(u)*\varphi(f)$. In the source,
\[
 \widehat u_{(0)}f=u_{(0)}f,\qquad
 \widehat u_{(1)}\widehat v=u_{(1)}v .
\]
In the target $F(\widehat u),F(\widehat v)$ have weights at least one. Since
$V'_r{}_{(m)}V'_s\subset V'_{r+s-m-1}$, projection to weight zero in the two identities selects precisely $(r,s)=(1,0)$ and $(1,1)$, respectively.
\end{proof}

\subsection{Changing the complete intersection presentation}

We will use only the four operations in \eqref{eq:lowdata}. In particular the simple pole of two momentum fields will play no role. Write $df$ for the one-form represented by $Tf$. In the local notation of Section~\ref{sec:uniformdescent}, with $\alpha,\beta$ one-forms,
\begin{align}
 P(v,\alpha)*f
 &=P\big(fv,f\alpha+\textstyle\sum_i(D_if)\,dv_i\big),\label{eq:rightaction}\\
 \langle P(v,\alpha),P(w,\beta)\rangle
 &=\alpha(w)+\beta(v)-\sum_{i,j}(D_jv_i)(D_iw_j).\label{eq:rightpair}
\end{align}
Here $v$ also denotes the vector field $\sum v_iD_i$. The first identity follows from Lemma~\ref{lem:composition} and the second from the double pole in \eqref{eq:canonical}. Writing $X=\rho(u)$ and $Y=\rho(v)$ locally, we obtain
\begin{align}
 (u*f)*g-u*(fg)&=(Xg)\,df,\notag\\
 \langle u*f,v\rangle-f\langle u,v\rangle
 &=\sum_i(D_i f)\big(Y(X_i)-X(Y_i)\big)=[Y,X]f .
 \label{eq:pairtest}
\end{align}
For any two-form $b$ the shift $G(b)u=u+\iota_{\rho(u)}b$ preserves these operations. Closedness is needed when one also requires preservation of the simple pole.

\begin{lemma}\label{lem:jointframes}
Identify the coordinate rings of two acyclic presentations \eqref{eq:ci} by any $\C$-algebra isomorphism. On the resulting common variety $X$ take the two families of seed tori, keeping their indices distinct. On every $T_i\cap T_j$ there are invertible $\C$-linear maps $M_{ij}$ from the weight-one fields of chart $j$ to those of chart $i$, compatible with restriction and satisfying \eqref{eq:lowdata} over the identity. They agree with the given matrix transitions within each family and satisfy $M_{ij}M_{jk}=M_{ik}$ on every triple intersection.
\end{lemma}
\begin{proof}
Let the two presentations be $f(x)=0$ and $g(y)=0$, where $x,y$ now denote the full lists of ambient coordinates. Choose polynomial representatives $y=h(x)$ and $x=k(y)$ for the identification and its inverse. In the common ambient space the graph ideal is
\[
 (f(x),y-h(x))=(g(y),x-k(y)).
\]
Indeed substitution in either quotient gives the prescribed coordinate ring and the two maps on generators are inverse. Denote the two lists by $F_1,F_2$, their Jacobians along the graph by $J^{(1)},J^{(2)}$. Write $F_2=CF_1$ and $F_1=C'F_2$ with polynomial matrices. Differentiating and restricting to the graph kills $(dC)F_1$ and $(dC')F_2$. Thus, for $L=C|_X$ and $L'=C'|_X$,
\[
 J^{(2)}=LJ^{(1)},\qquad J^{(1)}=L'J^{(2)},\qquad (L'L-I)J^{(1)}=0 .
\]
The original Jacobians have rank $n$ over $\operatorname{Frac}\A$ by the diagonal block of exchange partners in \eqref{eq:ci}. The extra $2n$ rows have an identity block in the new variables. Hence both graph Jacobians have rank $3n$ over the field, so $L'L=LL'=I$ there and therefore over $\A$. No rank assertion at singular points is required.

In the common column order $(x,y)$ use the respective matrices
\[
 \bar P_i=\begin{pmatrix}P_i&0\\ -\partial h&I\end{pmatrix}
 \quad(i\text{ in the first family}),\qquad
 \bar P_j=\begin{pmatrix}0&P_j\\ I&-\partial k\end{pmatrix}
 \quad(j\text{ in the second}).
\]
Here $P_i,P_j$ are as in \eqref{eq:adapted}. Put $\bar A_i=\bar P_i^{-1}d\bar P_i$ on either family. In the order putting its own variables first, $\bar A_i=\left(\begin{smallmatrix} A_i&0\\ *&0\end{smallmatrix}\right)$. The permutation is constant within each family, so
\[
 \tr(\bar A_i\wedge\bar A_j)=\tr(A_i\wedge A_j)
 \qquad (i,j\text{ in the same family}).
\]
Keep the original forms $B_i$.

Put $L_i=I$ on the first family and $L_i=L$ on the second. For $D_j=V_{ij}D_i$, let $\bar E_i$ have columns $D_{i,a}(x,y)^{\mathsf t}$. The chain rule gives
\[
 \bar P_i\bar E_i=\binom{I_n}{0},\qquad
 \bar E_j=\bar E_i V_{ij}^{\mathsf t},\qquad
 (0\ \ I_{3n})\bar P_i=L_iJ^{(1)} .
\]
Consequently
\[
 G_{ij}=\bar P_i\bar P_j^{-1}
 =\begin{pmatrix}V_{ij}^{\mathsf t}&*\\0&L_iL_j^{-1}\end{pmatrix},
 \qquad V_{ij}^{\pm1}\in\mathrm{GL}_n(\mathcal O(T_i\cap T_j)).
\]
For $V=V_{ij}$ put
\[
 \omega_{ij}=\tfrac12\big(\tr(\bar A_i\wedge\bar A_j)+B_i-B_j\big),
 \qquad C_{ij}^*=Q(V)+VK_i(\omega_{ij}),
\]
where $K_i$ uses the frame $D_i$. Write $P^{[i]}$ for the field $P$ of \eqref{eq:rightaction} in chart $i$ and put $p'_a=P^{[i]}(V_{a,*},(C_{ij}^*)_{a,*})$. The unique expansion $u=\sum_a p_{j,a}*v_a+\gamma$ with $\gamma$ a one-form gives
\begin{equation}\label{eq:mixedfields}
 \begin{aligned}
 M_{ij}u
 &=\sum_a p'_a*v_a+\gamma\\
 &=P^{[i]}\Big(vV,\ \gamma+\sum_{a,b}v_a(C_{ij}^*)_{ab}\eta_{i,b}
                 +\sum_{a,b}(D_{i,b}v_a)\,dV_{ab}\Big).
 \end{aligned}
\end{equation}
The last sum accounts for the order of the factors. This formula is regular, commutes with restriction, fixes one-forms and preserves the anchor. In particular $M_{ij}(Tf)=Tf$. For $p_{j,a}*f$ the first identity of \eqref{eq:pairtest} gives
\[
 M_{ij}\big((p_{j,a}*f)*g\big)
 =p'_a*(fg)+(D_{j,a}g)\,df=(p'_a*f)*g .
\]
On one-forms $*$ is ordinary multiplication. By skew symmetry of $K_i(\omega_{ij})$,
\[
 \big(\langle p'_a,p'_b\rangle\big)_{ab}
 =-S(V)+C_{ij}^*V^{\mathsf t}+V(C_{ij}^*)^{\mathsf t}=0 .
\]
For either $e_a=p_{j,a}$ or $e_a=p'_a$, the second identity of \eqref{eq:pairtest} gives
\[
 \langle e_a*f,e_b*g\rangle
 =g[D_{j,b},D_{j,a}]f+[fD_{j,a},D_{j,b}]g
 =-(D_{j,b}f)(D_{j,a}g).
\]
Pairings with one-forms depend only on the anchor. This proves \eqref{eq:lowdata} for all fields in weight one.

For the triple identity, put $N_{ij}=L_iL_j^{-1}$. Both logarithmic derivatives of $G_{ij}$ are block upper triangular. The contribution from the normal blocks is
\[
 \tr(N_{ij}^{-1}dN_{ij}\wedge dN_{jk}N_{jk}^{-1})=0 .
\]
Indeed, if neither block is the identity then $i,k$ belong to the same family, so $N_{jk}=N_{ij}^{-1}$. With $\theta=N_{ij}^{-1}dN_{ij}$, the trace is $-\tr(\theta\wedge\theta)=0$, even when $dL\ne0$. Hence, with $\alpha_{ijk}$ the tangent trace of Lemma~\ref{lem:composition},
\begin{align*}
 2(\omega_{ij}+\omega_{jk}-\omega_{ik})
 &=\tr\big((\bar A_i-\bar A_j)\wedge(\bar A_j-\bar A_k)\big)\\
 &=\tr\big(G_{ij}^{-1}dG_{ij}\wedge dG_{jk}G_{jk}^{-1}\big)
 =\alpha_{ijk}.
\end{align*}
By Lemma~\ref{lem:composition} the difference on the momentum column is
\[
 (M_{ij}M_{jk}-M_{ik})p_k
 =V_{ik}K_i\big(\omega_{ij}+\omega_{jk}-\omega_{ik}
                         -\tfrac12\alpha_{ijk}\big)\eta_i=0.
\]
Both sides agree on forms and preserve $*$, so they agree on all fields by \eqref{eq:mixedfields}. Since $M_{ii}=1$, we have $M_{ij}^{-1}=M_{ji}$. Within one family we recover \eqref{eq:endpoint}. For mixed pairs this argument makes no assertion about the simple pole of two weight-one fields.
\end{proof}

\subsection{From global fields to the fork}

\begin{theorem}\label{thm:abstract}
Let $\A$ be a coefficient-free complex cluster algebra of type $D_n$, $n\ge4$. For every acyclic seed $s'$ of $\A$ and every $\alpha\in\C$, the global sections
\[
 V^{\rm tag}_\alpha=\Gamma(U,\mathcal D^{\rm tag}_\alpha),
 \qquad V^{\rm mat}_{s'}=\Gamma(U,\mathcal D_{s'})
\]
are nonisomorphic as complex vertex algebras.
\end{theorem}
\begin{proof}
By Proposition~\ref{prop:taglift} the change of $\alpha$ induces an isomorphism on global sections. Suppose $F:V^{\rm tag}_{1/2}\to V^{\rm mat}_{s'}$ is an abstract isomorphism. We will deduce
\begin{equation}\label{eq:regularnecessary}
 \delta_{ik}=b_k-b_i\quad\text{on }T_i\cap T_k,\qquad
 b_i\in\Gamma(T_i,\Omega^2),
\end{equation}
where $\delta$ compares the tagged lifts with the \emph{fan} matrix lifts chosen in Proposition~\ref{prop:cube}. Only $i=0$ and $k=a,b$ are needed. No closedness is required.

Transport target functions by $\varphi^{-1}$, where $\varphi=\pi'_0F|_{\A}$ is the isomorphism of Lemma~\ref{lem:project}. Thus a target torus $D(q'_j)$ becomes $T'_j=D(\varphi^{-1}q'_j)$ in $X$. Write $U'=\bigcup_j T'_j$ and $W=U\cap U'$. The codimension estimate of Theorem~\ref{thm:global} and invariance under isomorphisms give
\[
 X\setminus W=(X\setminus U)\cup(X\setminus U'),\qquad
 \operatorname{codim}_X(X\setminus W)\ge2 .
\]
The transported tori need not be seed tori of the source. Apply Lemma~\ref{lem:jointframes} to the fan matrix presentation and the transported presentation for $s'$. Use $i,k$ for source indices and $j,\ell$ for target indices. In each $T_i$ the tagged and fan constructions use the same local free fields. For global weight-one fields $u,v$, \eqref{eq:lowdata} now reads
\[
 \rho(J_Fu)f=\rho(u)f\quad(f\in\A),\qquad
 \langle J_Fu,J_Fv\rangle=\langle u,v\rangle .
\]
These two identities suffice. We will restrict the global fields $J_Fu$ without localizing the map $F$.

\smallskip
\noindent\emph{Global fields with prescribed local symbols.}
Let $q_i$ be the product of the cluster coordinates of $T_i=D(q_i)$. We claim that for one $N$ there are global tagged fields $u_1,\ldots,u_n$ with
\[
 u_a|_{T_i}=p_{i,a}*q_i^N,\qquad \rho(u_a)|_{T_i}=q_i^N D_{i,a}.
\]
Indeed, in any other source chart $T_k$ write the tagged image of $p_{i,a}$ as $P(v,\gamma)$ over $R_k[q_i^{-1}]$ by Theorem~\ref{thm:surface}. Equation~\eqref{eq:rightaction} gives the coefficients of its product with $q_i^N$,
\[
 q_i^Nv,\qquad q_i^N\gamma+Nq_i^{N-1}\sum_l(D_{k,l}q_i)\,dv_l .
\]
Choose $N$ larger than every denominator exponent in $v,\gamma,dv_l$ for all $a,k$. This is possible since type $D_n$ has finitely many clusters. The resulting regular fields agree over the fraction field, hence on all overlaps. Since $q_i$ is a unit on $T_i$, the $\rho(u_a)$ form a frame there. This uses no surjectivity of the global anchor.

\smallskip
\noindent\emph{Comparison on a mixed overlap.}
On $T_i\cap T'_j$ define, for a global tagged field $u$ of weight one,
\[
 d_{ji}(u)=J_F(u)|_{T'_j}-M_{ji}(u|_{T_i}).
\]
The anchors agree on $\A$, hence on the localization $\mathcal O(T_i\cap T'_j)$. Thus $d_{ji}(u)$ is a regular one-form. Put $m(u)=M_{ji}(u|_{T_i})$. By \eqref{eq:rightpair}, one-forms pair trivially with one another and by evaluation with symbols. Subtracting the two pairings gives
\begin{equation}\label{eq:skewdifference}
 \begin{aligned}
 0&=\langle m(u)+d_{ji}(u),m(v)+d_{ji}(v)\rangle
                      -\langle m(u),m(v)\rangle\\
  &=d_{ji}(u)(\rho(v))+d_{ji}(v)(\rho(u)).
 \end{aligned}
\end{equation}
For $u=u_a$, $v=u_b$ this gives skew symmetry of the coefficients
\[
 b_{ji}(D_{i,a},D_{i,b})=q_i^{-N}d_{ji}(u_a)(D_{i,b}).
\]
They define a regular two-form on $T_i\cap T'_j$. Taking only $v=u_a$ in \eqref{eq:skewdifference} now gives, for \emph{every} global $u$ of weight one,
\begin{align*}
 d_{ji}(u)(D_{i,a})
 &=-q_i^{-N}d_{ji}(u_a)(\rho(u))\\
 &=-b_{ji}(D_{i,a},\rho(u))=(\iota_{\rho(u)}b_{ji})(D_{i,a}).
\end{align*}
This proves factorization through the symbol directly, without any module structure on the global weight-one space. Since $M_{ji}$ fixes one-forms,
\[
 J_F(u)|_{T'_j}=M_{ji}\,G_i(b_{ji})(u|_{T_i})
 \quad\text{on }T_i\cap T'_j .
\]

\smallskip
\noindent\emph{Extension and contradiction.}
For another target chart $\ell$, on the triple overlap we have
\[
 d_{\ell i}(u)=M_{\ell j}\big(J_F(u)|_{T'_j}-M_{ji}(u|_{T_i})\big)
              =M_{\ell j}d_{ji}(u)=d_{ji}(u)
\]
as one-forms, using the target transition and the mixed triple identity, respectively. Evaluating on the chosen $u_a$ gives $b_{\ell i}=b_{ji}$. Thus the forms glue on $T_i\cap W$. As $T_i$ is a torus and $T_i\setminus W$ has codimension at least two, every coefficient in the logarithmic basis belongs to
\[
 \bigcap_{\substack{\mathfrak p\subset R_i\\ \operatorname{ht}\mathfrak p=1}}
 (R_i)_{\mathfrak p}=R_i .
\]
This gives a unique regular two-form $b_i$ on $T_i$. In particular $b_a$ on $T_a$ and $b_b$ on $T_b$ are regular along the respective divisors $1+w=0$.

Finally put $u^{(i)}=u|_{T_i}$. On a source overlap the tagged transition is
\[
 u^{(i)}=G_i(\delta_{ik})M_{ik}u^{(k)} .
\]
Every $M$ preserves symbols and fixes forms, so $G_i(b)M_{ik}=M_{ik}G_k(b)$ for any two-form $b$. On $T_i\cap T_k\cap T'_j$ we obtain
\begin{align*}
 M_{jk}G_k(b_k)u^{(k)}
 &=J_F(u)|_{T'_j}=M_{ji}G_i(b_i)u^{(i)}\\
 &=M_{ji}G_i(b_i+\delta_{ik})M_{ik}u^{(k)}
 =M_{jk}G_k(b_i+\delta_{ik})u^{(k)} .
\end{align*}
Applying $M_{kj}$ gives $\iota_{\rho(u)}(b_i+\delta_{ik}-b_k)=0$. Taking the $n$ fields constructed on $T_i$ proves \eqref{eq:regularnecessary} on this dense open set and hence on $T_i\cap T_k$ by regularity.

At the fork, the calculation following \eqref{eq:forktest} gives
\[
 \rho_a(b_a)=\rho_b(b_b)=0,\qquad
 \rho_a(b_0)=-\rho_b(b_0).
\]
Combining \eqref{eq:forktest} with \eqref{eq:regularnecessary} yields
\[
 2=\rho_a(\delta_a)+\rho_b(\delta_b)
   =\rho_a(b_a)+\rho_b(b_b)-\big(\rho_a(b_0)+\rho_b(b_0)\big)=0 .
\]
This contradiction excludes $F$.
\end{proof}

\section{Exceptional trees and multiple edges}\label{sec:weighted}
\subsection{The exceptional trees \texorpdfstring{$E_6,E_7,E_8$}{E6, E7, E8}}\label{sec:exceptional}

Theorem~\ref{thm:global} gives the following test for each acyclic orientation of an exceptional tree. With $T_i$ the neighbour at $i$, one has
\[
 \Gamma(U,\mathcal D_s)_r
 =\Gamma(T_\varnothing,\mathcal D_s)_r
  \cap\bigcap_{i=1}^{n}\Gamma(T_i,\mathcal D_s)_r,\qquad n=6,7,8 .
\]
There is also a regularity criterion independent of the choice of edge formulas.

\begin{proposition}\label{prop:Eavoid}
In types $E_6,E_7,E_8$, any rationally path-independent system of conformal edge lifts regular with regular inverse on adjacent overlaps extends to all endpoint intersections.
\end{proposition}
\begin{proof}
By \cite[Corollary~5.16]{GELS} the rings are factorial, and by \cite[Corollary~2.3]{GLS} the cluster variables are nonassociate atoms. Thus for $P\in\operatorname{Spec}S_{\tau\sigma}$ of height one,
\[
 \mathfrak p=P\cap\A,\quad\operatorname{ht}\mathfrak p=1
 \quad\Longrightarrow\quad
 |E(\mathfrak p)|\le1,\qquad E(\mathfrak p)\cap(\tau\cup\sigma)=\varnothing .
\]
For a singleton remove its facet from the generalized associahedron \cite{CFZ}. Lemma~\ref{lem:facet} gives a path off the facet. For the empty set any path works. Apply Lemma~\ref{lem:divisorialcriterion}(i).
\end{proof}

\paragraph{A branching pentagon in $E_6$.}
Take the chain $1-2-3-4-5$ with $6$ joined to $3$, orienting every edge from $\{1,3,5\}$ to $\{2,4,6\}$. The six exchange numerators are
\[
 (1+x_2,\ 1+x_1x_3,\ 1+x_2x_4x_6,\ 1+x_3x_5,\ 1+x_4,\ 1+x_3).
\]
Keep $x_1,x_2,x_4,x_5$ fixed along the face at $3,6$. Put
\[
 m=x_2x_4,\quad X=x_3,\quad Y=mx_6,\quad
 u=\frac{1+Y}{X},\quad v=\frac{1+X+Y}{XY},\quad w=\frac{1+X}{Y}.
\]
At the first mutation, \eqref{eq:cube} changes the momenta in all three neighbouring directions, with $h_2=h_4=h_6=Y/(1+Y)$. Iterating \eqref{eq:matrixmutation} gives
\[
\begin{array}{c|cccccc}
 \text{slot}\ \backslash\ \text{mutation}& - &3&6&3&6&3\\\hline
 3&X&u&u&mw&mw&Y/m\\
 6&Y/m&Y/m&mv&mv&X&X\\
 F_{\rm active}&-&1+Y&1+u&m(1+v)&m(1+w)&1+X
\end{array}
\]
After removing the displayed monomial factors the sequence is
\[
 (X,Y)\to(u,Y)\to(u,v)\to(w,v)\to(w,X)\to(Y,X).
\]
The rescalings have constant logarithmic Jacobians. By Lemmas~\ref{lem:composition} and~\ref{lem:rawpent}, the elementary lifts around this face give
\[
 \Omega_{\rm raw}=\frac{XY}{(1+X)(1+Y)(1+X+Y)}
       \,\dl x_3\wedge(\dl x_2+\dl x_4+\dl x_6).
\]
For the normalized exchange $ab=1+s$ the equal-weight pentagon has coefficient $-3/5$ on the side $s$. Thus
\[
 S(a,b;s)=-\dl a\wedge\dl b+\tfrac35\dl a\wedge\dl s,\qquad
 \sum_{\rm face} S=-\Omega_{\rm raw}.
\]
In particular the cancellation includes the $x_2$ and $x_4$ components. These face corrections and the simultaneous matrix corrections each have the indicated sum.

\paragraph{Independence of the acyclic presentation.}\label{sec:comparison}
The next argument applies to $E_6,E_8$ and to even paths of type $A$. It uses the invertibility of $B$, which fails in $E_7$.

\begin{corollary}\label{cor:evenAcomparison}
In types $A_{2m},E_6,E_8$ the matrix sheaf is independent of the acyclic presentation up to gauges.
\end{corollary}
\begin{proof}
For an oriented Dynkin tree $G$ in this list there is a unique perfect matching. Only edge transpositions contribute to the determinant. Hence
\[
 \det B=\sum_{M\ {\rm perfect}}\prod_{\{i,j\}\in M}(-b_{ij}b_{ji})=1,
 \qquad U=X\quad\text{by \cite{CGGS}}.
\]
By \cite{LamSpeyerI} and \cite[Theorem~7.10 and Propositions~9.4, 9.6]{LamSpeyerII}, the absence of frozen variables and cycles gives
\[
 H^3_{\rm dR}(X)\simeq H^{3,(2,2)}\oplus H^{3,(3,3)}
 \simeq H^1(G,\C)\oplus0=0 .
\]
For the difference cocycle of two presentations on the smooth affine $X$,
\[
 H^1(X,\Omega_X^2)=0\ \Longrightarrow\ \delta_{ij}=b_j-b_i
 \ \Longrightarrow\ db_i=db_j\ \Longrightarrow\ db_i=dB|_{T_i}
\]
for a global two-form $B$, by the vanishing just proved. The forms $b_i-B|_{T_i}$ solve \eqref{eq:criterion}.
\end{proof}

\subsection{\texorpdfstring{The hexagon in $B_2=C_2$ and the octagon in $G_2$}{The hexagon in B2 = C2 and the octagon in G2}}

Fix $d=2$ or $3$, corresponding to $B_2=C_2$ or $G_2$, respectively. Start with $z_0=x,z_1=y$ and put
\begin{equation}\label{eq:weightedrecurrence}
 z_{j-1}z_{j+1}=1+z_j^{e_j},\qquad
 e_j=\begin{cases}d,&j\text{ odd},\\1,&j\text{ even}.\end{cases}
\end{equation}
The periods are $N_2=6$ and $N_3=8$ \cite[Section~6]{FZI}. To record the charts explicitly, put
\[
 \begin{gathered}
 A=1+y^d,\qquad B=x+A,\qquad C=(1+x)^2+y^d,\\
 D=x^3+3x^2+3xA+A^2,\qquad E=(1+x)^3+y^d .
 \end{gathered}
\]
Iteration of \eqref{eq:weightedrecurrence} gives
\[
 \begin{array}{c|l}
 d&(z_2,\ldots,z_{N_d-1})\\\hline
 2&\displaystyle\left(\frac A x,\frac B{xy},\frac C{xy^2},\frac{1+x}y\right)\\[7pt]
 3&\displaystyle\left(\frac A x,\frac B{xy},\frac D{x^2y^3},\frac C{xy^2},
          \frac E{xy^3},\frac{1+x}y\right).
 \end{array}
\]
In both cases $(z_{N_d},z_{N_d+1})=(x,y)$.
 In the ordered torus coordinates $(z_{j-1},z_j)$ an edge mutates the first coordinate and then writes the next pair as $(z_j,z_{j+1})$. Define
\[
 h_j=\frac{e_jz_j^{e_j}}{1+z_j^{e_j}},\qquad
 k_j=\frac{e_j^2z_j^{e_j}}{(1+z_j^{e_j})^2},\qquad
 c_2=1,\quad c_3=\tfrac32.
\]
The two-form used on that directed edge is
\begin{equation}\label{eq:weightededge}
 \omega_j=(c_d-h_j)\,\dl z_{j-1}\wedge\dl z_j
  =-\dl z_{j-1}\wedge\dl z_{j+1}
     +c_d\,\dl z_{j-1}\wedge\dl z_j.
\end{equation}
On the adjacent overlap $z_{j-1},z_j,z_{j+1}$ are units, so $\omega_j$ is regular and $d\omega_j=0$. Use $-\omega_j$ on the reverse edge and the elementary momentum lift with this gauge.

\begin{theorem}\label{thm:weightedranktwo}
In types $B_2=C_2$ and $G_2$ the lifts \eqref{eq:weightededge} descend on all overlaps and are gauge equivalent to the matrix construction for every acyclic presentation.
\end{theorem}
\begin{proof}
Let $q=\dl x$, $r=\dl y$, $\dl z_j=l_j(q,r)^{\mathsf t}$, and set
\[
 J_j=\binom{l_j}{l_{j+1}}=H_jJ_{j-1},\qquad
 H_j=\begin{pmatrix}0&1\\-1&h_j\end{pmatrix},\qquad J_0=I_2.
\]
Then $\det J_j=1$, so $\dl z_{j-1}\wedge\dl z_j=q\wedge r$. For $A_j=J_j^{-1}dJ_j$, $v_j=J_{j-1}^{-1}(1,0)^{\mathsf t}$,
\begin{align*}
 \Delta_j&=A_j-A_{j-1}=J_{j-1}^{-1}H_j^{-1}dH_j J_{j-1}=-k_j v_jl_j\,\dl z_j,\\
 l_iv_j&=\det(l_i,l_j),\qquad
 \tr(\Delta_i\wedge\Delta_j)=-k_ik_j\det(l_i,l_j)^3 q\wedge r .
\end{align*}
Thus \eqref{eq:loop} and $A_0=0$ give $\Omega_{\rm raw}=R_d q\wedge r$, where
\begin{equation}\label{eq:weightedraw}
 R_d=\frac12\sum_{1\le i<j\le N_d}k_ik_j\det(l_i,l_j)^3
     =\sum_{j=1}^{N_d}h_j-N_dc_d.
\end{equation}

We prove the second equality by showing that $R_d-\sum h_j$ is a bounded Laurent polynomial on the positive quadrant. First locate the possible poles.

The shift $z_j\mapsto z_{j+2}$ preserves the pattern. It suffices to study the divisors of $z_0,z_1$ in the presentation
\[
 z_0z_2=1+z_1^d,\qquad z_{-1}z_1=1+z_0.
\]
For $z_0=0$ put $(z_1,z_2)=(\zeta,s)$, $\zeta^d=-1$. The recurrence gives
\[
 \begin{array}{c|l}
 d&(z_3,\ldots,z_{N_d-1})\\\hline
 2&((1+s)/\zeta,-(s+2),1/\zeta)\\
 3&((1+s)/\zeta,-(s^2+3s+3),-(s+2)\zeta,-(s+3),1/\zeta).
 \end{array}
\]
For $z_1=0$ put $(z_0,z_2,z_3)=(-1,-1,s)$ using $z_3=(z_{-1}+z_1^{d-1})/z_0$. Then
\[
 \begin{array}{c|l}
 d&(z_4,\ldots,z_{N_d-1})\\\hline
 2&(-(1+s^2),-s)\\
 3&(-(1+s^3),-s^2,s^3-1,-s).
 \end{array}
\]

Thus at a generic point of $z_m=0$ every other $z_j$ is a unit. The possible poles of $R_d-\sum h_j$ on the initial torus occur only along these divisors, by the Laurent phenomenon and \eqref{eq:weightedrecurrence}.

At the generic point $\mathfrak p$ of such a divisor put $t=z_m$, $e=e_m$, $f=e_{m\pm1}$. Use $-,0,+$ locally for $m-1,m,m+1$. Then
\[
 a=1+z_{m-1}^f=t z_{m-2},\qquad b=1+z_{m+1}^f=t z_{m+2},
 \qquad a+b=ab+1-(1+t^e)^f .
\]
Both $a,b$ have order one in $t$. Only $\Delta_-,\Delta_0,\Delta_+$ can have poles. Their sum $A_{m+1}-A_{m-2}$ is regular since both endpoint pairs consist of units and $\det J_j=1$. As $\sum_j\Delta_j=0$, the trace sum is invariant under a cyclic shift. Group the three consecutive increments together. Their mixed terms with the remaining increments are regular. Using $\det(l_-,l_+)=h_0$ gives
\[
 R_d\equiv\tfrac12\left(k_0(k_-+k_+)+k_-k_+h_0^3\right)
 \pmod{\mathcal O_{X,\mathfrak p}} .
\]
If $e=d$, then $k_0,h_0=O(t^d)$ and $k_\pm=O(t^{-2})$. Both displayed terms are regular, as is $h_-+h_+=2-(a+b)/(ab)$. If $e=1$, then $f=d$, $a+b=-dt+O(t^2)$ and
\begin{align*}
 R_d&\equiv\frac{d^2t}{2a^2b^2}\big(d^2t^2-a^2-b^2\big)
 \equiv\frac{d^2t}{ab},\\
 h_-+h_+&=2d-d(a+b)/(ab)\equiv\frac{d^2t}{ab}.
\end{align*}
Here $k_-=d^2(a-1)/a^2$ and $k_+=d^2(b-1)/b^2$. This proves Laurent regularity.

For $x,y>0$, the bounds $0<h_j<e_j$, $0<k_j\le e_j^2/4$ and the recurrence $l_{j+1}=h_jl_j-l_{j-1}$ bound $R_d-\sum h_j$ uniformly. A Laurent polynomial bounded on $(0,\infty)^2$ is constant, by fixing each variable in turn. Along $(x,y)=(s,s^5)$ as $s\to\infty$, write $z_j\sim s^{m_j}$. Then
\[
 m_{j+1}=\max(0,e_jm_j)-m_{j-1},\qquad
 \begin{array}{c|c|c}
 d&(m_0,\ldots,m_{N_d-1})&\lim\sum h_j\\\hline
 2&(1,5,9,4,-1,-4)&6\\
 3&(1,5,14,9,13,4,-1,-4)&12 .
 \end{array}
\]
All $k_j\to0$, so $R_d\to0$. This proves \eqref{eq:weightedraw}, hence $\Omega_{\rm raw}+\sum_j\omega_j=0$.

At each divisor at most one variable is forbidden. Deleting its two consecutive clusters leaves a path, so Lemma~\ref{lem:divisorialcriterion}(i) gives regularity on full overlaps.

Take any initial pair $(z_i,z_{i+1})$. The two single mutations suffice for the intersection test together with the initial torus. Relative to \eqref{eq:cube} the differences on the forward and backward edges are
\[
 \delta_+=c_d\,\dl z_{i+1}\wedge\dl z_{i+2},\qquad
 \delta_-=-c_d\,\dl z_{i-1}\wedge\dl z_i .
\]
They are regular on their respective target tori. Use $b_0=0$, $b_\pm=\delta_\pm$ and Lemma~\ref{lem:divisorialcriterion}(ii).
\end{proof}

\begin{corollary}\label{cor:ranktwoextension}
Both rank-two sheaves extend conformally across the unique deep point of the smooth affine surface $X$.
\end{corollary}
\begin{proof}
The preceding specializations give, with $T_{ij}$ denoting the torus of $(z_i,z_j)$,

\[
\begin{array}{c|c}
\text{condition}&\text{chart or point}\\\hline
z_0z_1\ne0 & T_{01}\\
z_0=0,\ z_2\ne0 & T_{12}\\
z_0=z_2=0 & T_{34}\\
z_1=0,\ z_3\ne0 & T_{23}\\
z_1=z_3=0 & p\ (z_{2j}=-1,\ z_{2j+1}=0).
\end{array}
\]
Thus $X\setminus U=\{p\}$.

Put $(y,t,s)=(z_1,z_2,z_3)$. The acyclic presentation gives
\[
 t=ys-1,\qquad z_0=(1+y^d)/t,\qquad z_{-1}=(s+y^{d-1})/t,
\]
\[
 \mathcal O(V)=\C[y,s,(t(1+y^d))^{-1}]
\]
for $V=D(z_0z_2)$. Here $p=(0,0)$ and $V\setminus\{p\}=(V\cap T_{12})\cup(V\cap T_{23})=D_V(y)\cup D_V(s)$.

Include the ordinary free fields in coordinates $y,s$ on $V$ in \eqref{eq:adapted}, using $E_V$ dual to $dy,ds$ and any $JS_V=1$. Since $\Omega^3_V=0$, we may take $B_V=0$. To check \eqref{eq:endpoint} over the function field it suffices to reach one seed. Use the factorization
\[
 (y,s)_{\rm ord}\longrightarrow(y,s)_{\log}\longrightarrow(y,ys)_{\log}
 \longrightarrow(y,ys-1)_{\log}.
\]
The middle change is monomial. Each other step is a product of one-dimensional changes. For $D'=vD$ in dimension one the field
\[
 \np{p v}+\frac{(Dv)^2}{2v}\,\eta
\]
has the prescribed symbol and zero double pole by \eqref{eq:canonical}. Its simple pole with itself vanishes by skew-symmetry, and the inverse follows from Lemma~\ref{lem:composition} since two-forms in one variable vanish. Here $\eta$ is dual to $D$. The resulting rank-two lift and \eqref{eq:endpoint} have the same symbol and symmetric correction, so differ by a two-form, automatically closed in dimension two. This proves the rational identity needed for the extension. The endpoint coefficients are regular by the proof of Theorem~\ref{thm:correction}.

Finally $\mathcal O(V\setminus\{p\})=\mathcal O(V)$ extends the ordered coefficients of $L$ and of all fixed-weight sections. The conformal identities extend by injectivity. Apply Theorem~\ref{thm:weightedranktwo} to transfer the extension to the cycle construction.
\end{proof}

\subsection{Rank-two faces and the double edges of \texorpdfstring{$B_n,C_n,F_4$}{Bn, Cn, F4}}

\begin{proposition}\label{prop:weightedface}
Let $i,j$ be the mutable slots of a finite rank-two face, with exterior coordinates $u_a$. For $d=-b_{ij}b_{ji}\in\{1,2,3\}$, set in each seed
\begin{equation}\label{eq:face-rescaling}
 m_i=\prod_a u_a^{-b_{aj}/b_{ij}},\qquad
 m_j=\prod_a u_a^{-b_{ai}/b_{ji}},\qquad w_i=z_i/m_i,\quad w_j=z_j/m_j .
\end{equation}
For an edge mutating $i$ in the directed cycle, the normalized exchange and its correction are
\begin{equation}\label{eq:face-correction}
 w_i w_i'=1+w_j^{|b_{ji}|},\qquad
 \omega_i=-\dl w_i\wedge\dl w_i'+c_d\,\dl w_i\wedge\dl w_j.
\end{equation}
Here $(c_1,c_2,c_3)=(\tfrac35,1,\tfrac32)$. These forms give conformal lifts on the original adjacent overlaps, with rational composition the identity after relabeling, including all momenta. For $d=0$, the elementary lifts commute.
\end{proposition}
\begin{proof}
Pass to a common root cover of the $u_a$ clearing all denominators. With $Y_i=\prod_k z_k^{b_{ki}}$ one has
\begin{align*}
 Y_i&=w_j^{b_{ji}},\quad Y_j=w_i^{b_{ij}},\qquad
 M_i^\pm=m_j^{[\pm b_{ji}]_+}\prod_a u_a^{[\pm b_{ai}]_+},\quad M_i^+/M_i^-=1,\\
 z_i z'_i&=M_i^+(1+w_j^{|b_{ji}|}),\qquad
 m'_j=m_j,\qquad m_i m'_i=M_i^+ .
\end{align*}
The last equality follows from \eqref{eq:matrixmutation} since the $u_a$ exponent is
\[
 \frac{b'_{aj}-b_{aj}}{b_{ij}}
 =\begin{cases}{[b_{ai}]_+}&b_{ij}>0,\\ {[-b_{ai}]_+}&b_{ij}<0.\end{cases}
\]
This is the exponent of $M_i^-$ for $b_{ij}<0$ and of $M_i^+$ for $b_{ij}>0$. Thus $w'_j=w_j$ and \eqref{eq:face-correction} follows. The normalized scales return after relabeling. If $C_\tau$ is the monomial change and $\phi_e$ the normalized lift, then
\[
 \prod_{e=(\tau,\sigma)} C_\tau(\phi_e\otimes1)C_\sigma^{-1}
 =C_{\tau_0}\Big((\prod_e\phi_e)\otimes1\Big)C_{\tau_0}^{-1}=1
\]
by Theorem~\ref{thm:weightedranktwo} or Lemma~\ref{lem:rawpent} with sides $1$ and equal weights. In the latter case the nonconstant side has coefficient $-3/5$ in \eqref{eq:mainform}, giving $c_1=3/5$. Since
$\dl w_i=\dl z_i+\sum_a(b_{aj}/b_{ij})\dl u_a$,
the corrections descend to the original overlaps. For $d=0$ each numerator involves only exterior coordinates, so the two elementary lifts add commuting increments to each exterior momentum.
\end{proof}

\paragraph{The end edge of $B_n$ and $C_n$.}
For $n\ge3$ orient the chain towards $n$ and put $u=x_{n-2}$. Write $X$ for the variable mutated first in the normalized hexagon. The two positions of the larger exponent in \eqref{eq:face-rescaling} give
\[
 \begin{array}{c|c|c|cc}
 (b_{n-1,n},b_{n,n-1})& i &F_i & X&Y\\\hline
 (1,-2)&n-1& u+x_n^2 & x_{n-1} & x_n/\sqrt u\\
 (2,-1)&n&1+x_{n-1}^2 & x_n/u & x_{n-1}.
 \end{array}
\]
In both rows $XX'=1+Y^2$. With $q_i=\dl x_i$, the first correction equals
\[
 \frac{1-Y^2}{1+Y^2}\,\dl X\wedge\dl Y
 =\begin{cases}
 \displaystyle\frac{u-x_n^2}{u+x_n^2}\,q_{n-1}\wedge(q_n-\tfrac12\dl u),\\[6pt]
 \displaystyle\frac{1-x_{n-1}^2}{1+x_{n-1}^2}\,(q_n-\dl u)\wedge q_{n-1},
 \end{cases}
\]
in the indicated order. The fixed vertex $n-2$ contributes in each orientation.

\paragraph{The interior edge of $F_4$.}
Orient $1\to2\to3\to4$ with $b_{23}=1$, $b_{32}=-2$ and single end arrows. Set $u=x_1$, $v=x_4$. Then
\[
 (F_2,F_3)=(u+x_3^2,x_2+v),\quad X=x_2/v,\quad Y=x_3/\sqrt u .
\]
Writing the physical variables as $m_j z_j$ with $(z_0,z_1)=(X,Y)$, \eqref{eq:face-rescaling} gives
\[
 (m_0,\ldots,m_7)=(v,\sqrt u,u/v,\sqrt u,v,v/\sqrt u,v,\sqrt u).
\]
The first correction is
\[
 \frac{u-x_3^2}{u+x_3^2}
 (\dl x_2-\dl v)\wedge(\dl x_3-\tfrac12\dl u).
\]
The other five follow from \eqref{eq:weightededge} by $\dl z_j=\dl(m_jz_j)-\dl m_j$. Both exterior directions occur, and $(m_6,m_7)=(m_0,m_1)$.

Proposition~\ref{prop:weightedface} treats one face at a time. In higher rank a single edge can belong to several faces. Theorem~\ref{thm:correction} supplies a simultaneous system of transitions on the whole atlas.

\paragraph{Funding.}
The National Natural Science Foundation of China (grant 12271085) and the Natural Science Foundation of Heilongjiang Province (grant PL2024A007) supported this work in part.

\paragraph{Data availability statement.}
No external datasets were used.

\paragraph{Conflict of interest.}
The authors declare no competing interests.

\paragraph{Use of AI tools.}
The authors used ChatGPT (version GPT 6.3 Astra, OpenAI) solely for language polishing and for checking that the conclusions stated in the paper are consistent with the results proved. The tool did not contribute to the formulation of the problems, to the mathematics, or to the results. The authors directed all use of the tool, reviewed and verified all of its output, and take full responsibility for the content of the manuscript.

\end{document}